\documentclass[11pt,a4paper,reqno]{amsart}
\usepackage[T1]{fontenc}
\usepackage[utf8]{inputenc}
\usepackage[english]{babel}
\usepackage{lmodern}
\usepackage{amsmath,amssymb,amsthm,mathtools}
\usepackage[margin=21.5mm,footskip=27pt]{geometry}
\usepackage{microtype}
\usepackage[unicode,colorlinks=true,allcolors=blue]{hyperref}
\hypersetup{
  pdftitle={Plotkin’s Conjectures and the Classification of Dimension Quotients},
  pdfauthor={Artur Tursunbaev}
}
\makeatletter
\def\@settitle{\begin{center}\normalfont\large\bfseries\@title\end{center}}
\makeatother
\numberwithin{equation}{section}
\newtheorem{theorem}{Theorem}[section]
\newtheorem{conjecture}{Conjecture}
\newtheorem*{kourovka}{Problem~16.66 of the Kourovka Notebook}
\newtheorem{lemma}[theorem]{Lemma}
\newtheorem{proposition}[theorem]{Proposition}
\newtheorem{corollary}[theorem]{Corollary}
\theoremstyle{definition}

\theoremstyle{remark}

\newcommand{\Z}{\mathbb Z}
\newcommand{\Q}{\mathbb Q}
\newcommand{\Zloc}{\Z_{(p)}}
\title[Plotkin's Conjectures and the Classification of Dimension Quotients]
{Plotkin's Conjectures and the Classification of Dimension Quotients}

\author{Artur Tursunbaev}

\address{St.~Petersburg State University,
Universitetskii pr.~28,
St.~Petersburg 198504, Russia}

\email{\href{mailto:tursunbaev.art@gmail.com}{tursunbaev.art@gmail.com}}

\date{}
\subjclass[2020]{Primary 20F14, 17B05;\newline
\hspace*{\parindent}Secondary 20F16, 20F18, 20F12, 20C05, 17B30, 17B35, 16S34}
\newcommand{\LL}{\mathcal L}
\newcommand{\id}{\operatorname{id}}
\DeclareMathOperator{\Prim}{Prim}
\newcommand{\Gr}{\mathcal G}
\newcommand{\df}{\coloneqq}
\newcommand{\letterof}[1]{\langle #1\rangle}
\newcommand{\flie}{f_{\mathrm{Lie}}}
\newcommand{\glie}{g_{\mathrm{Lie}}}
\newcommand{\slie}{s_{\mathrm{Lie}}}
\newcommand{\HH}{\mathcal H}
\begin{document}

\begin{abstract}
We prove both of B.~I.~Plotkin's conjectures on dimension subgroups and their analogues for Lie rings.
For each fixed index, we give a complete classification of dimension quotients,
which is the same for groups and Lie rings.
We prove that every nontrivial dimension quotient of a metabelian group has exponent two.
For each $n\ge4$, the dimension quotients of metabelian groups and of metabelian Lie rings
are precisely the elementary abelian $2$-groups.
We solve Problem~16.66 of the Kourovka Notebook.
In particular, among nilpotent groups of class~$c$, the largest index of a nontrivial term
in the dimension series is asymptotic to $c^2/4$. The same asymptotic formula holds for Lie rings.
We answer both questions of N.~Gupta and Yu.~V.~Kuz'min on the centrality of dimension quotients.
\end{abstract}

\maketitle

\section{Introduction}

Let $G$ be a group and let $\Delta\df\Delta(G)$ be the augmentation ideal of $\Z[G]$.
The lower central series and the dimension series of $G$ are defined by
\[
 \gamma_1(G)\df G,\qquad \gamma_{n+1}(G)\df[\gamma_n(G),G],\qquad
 D_n(G)\df G\cap(1+\Delta^n)\quad(n\ge1).
\]
For all $n\ge1$ we have $\gamma_n(G)\le D_n(G)$.
The question of whether these two series coincide is known as the dimension subgroup problem.

In 1937, Magnus~\cite[Theorem~III]{Mag} proved that if $G$ is free,
then $D_n(G)=\gamma_n(G)$ for all $n$. For arbitrary groups,
equality holds for $n\le3$ (see~\cite[Corollary~1]{BG}). In 1972, Rips~\cite[\S\,2]{Rips}
constructed a finite $2$-group of class~$3$ with $D_4(G)\ne1$.

Now let $L$ be a Lie ring over $\Z$ and let $\omega(L)$ be the augmentation
ideal of its universal enveloping algebra $U(L)$. By the
Poincar\'e--Birkhoff--Witt (PBW) theorem over $\Z$, we identify $L$ with its image in $U(L)$.
\[
 \gamma_1(L)\df L,\qquad \gamma_{n+1}(L)\df[\gamma_n(L),L],\qquad
 D_n(L)\df L\cap\omega(L)^n.
\]
For all $n\ge1$ we have $\gamma_n(L)\subseteq D_n(L)$. Bartholdi and Passi~\cite[p.~1301]{BP} proved
that $D_2(L)=\gamma_2(L)$ and $D_3(L)=\gamma_3(L)$ and constructed
a Lie ring with $D_4(L)\ne\gamma_4(L)$.

In 1973, B.~I.~Plotkin~\cite[pp.~196--197]{Plotkin} posed the following two problems.

\begin{conjecture}[Plotkin]\label{plotkin1}
For every group $G$,
\[
 D_\omega(G)\df\bigcap_{n\ge1}D_n(G)=\bigcap_{n\ge1}\gamma_n(G)\eqqcolon\gamma_\omega(G).
\]
\end{conjecture}

\begin{conjecture}[Plotkin]\label{plotkin2}
For each $c\ge1$ there is a positive integer $m=m(c)$
such that $D_m(G)=1$ for every nilpotent group $G$ of class at most $c$.
\end{conjecture}

As Plotkin observed, Conjecture~\ref{plotkin2}
implies Conjecture~\ref{plotkin1}. For finitely generated groups, Conjecture~\ref{plotkin1}
follows from~\cite[Theorem~1]{Plotkin}, since their nilpotent quotients have finite Pr\"ufer rank.
Conjecture~\ref{plotkin2} is equivalent to the assertion that every nilpotent group
admits a faithful representation that is stable of finite class.

For Lie rings we consider the following analogues of Plotkin's conjectures
(see~\cite[\S\,1.3]{LieSubrings}).

\begin{conjecture}\label{lie1}
For every Lie ring $L$,
\[
 D_\omega(L)\df\bigcap_{n\ge1}D_n(L)=\bigcap_{n\ge1}\gamma_n(L)\eqqcolon\gamma_\omega(L).
\]
\end{conjecture}

\begin{conjecture}\label{lie2}
For each $c\ge1$ there is a positive integer $m=m(c)$
such that $D_m(L)=0$ for every nilpotent Lie ring $L$ of class at most $c$.
\end{conjecture}

Passing to $L/\gamma_{c+1}(L)$ shows that Conjecture~\ref{lie2}
is equivalent to the inclusion $D_{m(c)}(L)\subseteq\gamma_{c+1}(L)$
for all Lie rings $L$.

It follows from~\cite[Corollaries~D and~E]{LieSubrings} that $D_5(L)\subseteq\gamma_4(L)$ for every Lie ring $L$
and that, for metabelian Lie rings, $D_{2c-1}(L)\subseteq\gamma_{c+1}(L)$
whenever $c\ge2$.

Let $\ell(0)\df1$ and $\ell(m)\df\operatorname{lcm}(1,\ldots,m)$ for $m\ge1$.
Both of Plotkin's conjectures and their analogues for Lie rings follow from our first theorem.

\begin{theorem}\label{pair}
Let $a\le b$ be positive integers. If $\ell(b-1)\mid\ell(a)$,
then for every group $G$ and every Lie ring $L$,
\begin{equation}\label{ab}
 D_{ab+1}(G)\le\gamma_{a+b}(G),\qquad
 D_{ab+1}(L)\subseteq\gamma_{a+b}(L).
\end{equation}
For any $a\le b$ and any prime $p$ with $a\le p\le b$, there exist a finite $p$-group $G$
and a finite Lie ring $L$ whose additive group is a $p$-group, both of class $a+b-1$,
such that
\[
 D_{p(a+b-p)}(G)\ne1,\qquad D_{p(a+b-p)}(L)\ne0.
\]
\end{theorem}

The condition $\ell(b-1)\mid\ell(a)$ holds if and only if, for every prime $p$
and every $k\ge1$, $p^k<b$ implies $p^k\le a$. If one of the integers $a,b$ is prime,
the index $ab+1$ in~\eqref{ab} cannot be decreased. If $a<p<b$ for some
prime $p$, both inclusions can fail, since $p(a+b-p)>ab$.

Taking $a+b=c+1$ and $0\le b-a\le1$, we obtain
\begin{equation}\label{bound}
 D_{m(c)}(G)\le\gamma_{c+1}(G),\qquad D_{m(c)}(L)\subseteq\gamma_{c+1}(L),
 \qquad m(c)\df\left\lfloor\frac{(c+1)^2}{4}\right\rfloor+1.
\end{equation}
This proves Conjectures~\ref{plotkin2} and~\ref{lie2}.
Taking intersections gives Conjectures~\ref{plotkin1} and~\ref{lie1}.

Our second main result describes the dimension quotients
$D_n/\gamma_n$ for fixed $n$. For groups, these quotients
are abelian~\cite{GK92}, and their exponent is bounded in terms of $n$
by Sjogren's theorem~\cite[Theorem~2.15]{Sj}. For Lie rings we consider
the additive group of the quotient. The Lie bracket on the quotient vanishes identically since
$[D_n(L),L]=\gamma_{n+1}(L)$~\cite[Theorem~B]{LieSubrings}.

Using homotopy groups of spheres, Bartholdi and Mikhailov~\cite[Theorem~A]{BM}
proved that for every abelian group $A$ of bounded exponent
and every sufficiently large $n$, there exists a group $G$ such that
$A$ embeds in $D_n(G)/\gamma_n(G)$. For Lie rings, they showed that
elements of every prime order occur in dimension quotients~\cite[Theorem~$1.2'$]{BM} and noted that they did not know
whether a dimension quotient could contain an element of order $p^2$
for even a single prime $p$~\cite[\S\,1.4, p.~829]{BM}.

We now describe the abelian groups isomorphic to the entire quotient $D_n/\gamma_n$ for a given $n$.

\begin{theorem}\label{classification}
Let $n\ge3$. For any abelian group $A$, the following conditions are equivalent.
\par\noindent\textup{(i)} $A\cong D_n(G)/\gamma_n(G)$ for some group $G$.
\par\noindent\textup{(ii)} $A\cong D_n(L)/\gamma_n(L)$ for some Lie ring $L$.
\par\noindent\textup{(iii)} $\ell(n-2)A=0$.
\par\noindent Moreover, one may require that
\[
 \gamma_n(G)=D_{n+1}(G)=1,\qquad \gamma_n(L)=D_{n+1}(L)=0.
\]
If $A$ is finite, both $G$ and $L$ can be chosen to be finite.
\end{theorem}

Thus, for each $n\ge3$, the dimension quotients $D_n/\gamma_n$ of groups and of Lie rings
are precisely the abelian groups of the form
\begin{equation}\label{primary}
 \bigoplus_{\substack{p\ \text{prime},\ k\ge1\\ p^k\le n-2}}
 \bigl(\Z/p^k\Z\bigr)^{(\kappa_{p,k})},
\end{equation}
where the multiplicities $\kappa_{p,k}$ are arbitrary cardinals, including zero.
Indeed, by Pr\"ufer's theorem, every abelian group of bounded exponent
is a direct sum of cyclic groups of prime power order with uniquely determined multiplicities.
Condition~\textup{(iii)} is equivalent to each summand being annihilated by
$\ell(n-2)$, and for a prime $p$ and $k\ge1$ we have
\[
 \ell(n-2)(\Z/p^k\Z)=0\quad\Longleftrightarrow\quad
 p^k\mid\ell(n-2)\quad\Longleftrightarrow\quad p^k\le n-2.
\]

For a nonzero abelian group of finite exponent $e$, the least $n$
for which the group occurs as $D_n/\gamma_n$ is $2+\max_{p\mid e}p^{v_p(e)}$,
where $p$ ranges over the prime divisors of $e$.

\smallskip\noindent\textbf{\boldmath Elements of order $p^k$.}
Let $n\ge3$, $p$ be prime and $k\ge1$. If $n<p^k+2$, no
dimension quotient $D_n/\gamma_n$ contains an element of order $p^k$,
since $p^k\nmid\ell(n-2)$. If $n\ge p^k+2$, there exist a group $G$
and a Lie ring $L$ for which we have embeddings
\[
 \frac{D_n(G)}{\gamma_n(G)}
 \ \hookleftarrow\ \Z/p^k\Z\ \hookrightarrow\
 \frac{D_n(L)}{\gamma_n(L)}.
\]
Moreover, one can choose a finite $p$-group $G$ and a finite Lie ring $L$
whose additive group is a $p$-group so that both embeddings are isomorphisms
(see~\S\,\ref{realization}).

Let $s(n)$ and $\slie(n)$ be the least positive integers such that
$D_n(G)^{s(n)}\le\gamma_n(G)$ and $\slie(n)D_n(L)\subseteq\gamma_n(L)$
for all $G$ and $L$, respectively. Applying Theorem~\ref{classification}
with $A=\Z/\ell(n-2)\Z$, we obtain
\[
 s(n)=\slie(n)=\ell(n-2)\qquad(n\ge3).
\]
The integer $\ell(n-2)$ also annihilates the dimension quotients of arbitrary $N$-series
(Propositions~\ref{weightedexponent} and~\ref{lieexp}).
For $n=5$ we obtain all abelian groups $A$ with $6A=0$, so
Tahara's bound~\cite[Corollary~6.11, pp.~171--172]{Tah} is sharp.

\smallskip\noindent\textbf{Metabelian groups.}
In 1990 Gupta~\cite{G90} constructed, for each $n\ge4$, a finite metabelian
$2$-group $G$ with $D_n(G)\ne\gamma_n(G)$. In his 1991 paper~\cite{G91}
he proved that the exponent of every dimension quotient of a metabelian
group is a power of two (see also~\cite[p.~824]{BM}).
In Theorem~\ref{metbound} we prove that for every metabelian group $G$,
\[
 D_n(G)^2\le\gamma_n(G)\qquad(n\ge1).
\]
Thus two is the optimal bound for metabelian groups in every degree $n\ge4$.
The corresponding inclusion $2D_n(L)\subseteq\gamma_n(L)$ for metabelian
Lie rings was proved by Passi and Sicking~\cite{PS}.

\smallskip\noindent\textbf{Corollary.}
\emph{For each fixed $n\ge4$, the dimension quotients of metabelian groups
are precisely the elementary abelian $2$-groups. In other words, for every
metabelian group $G$ there is a set $I$ such that}
\[
 \boxed{\frac{D_n(G)}{\gamma_n(G)}\cong
 \bigoplus_{\alpha\in I}\Z/2\Z}.
\]
\emph{Conversely, every such direct sum occurs.}

To estimate the largest index of a nontrivial term in the dimension series and locate
$D_c(G)$ in the upper central series, put
\[
 f(c)\df\sup\{n\ge1\mid\exists\,G\colon D_n(G)\ne1\},\qquad
 g(c)\df\max\{r\ge0\mid\exists\,G\colon D_c(G)\not\le\zeta_r(G)\},
\]
where $G$ ranges over the nilpotent groups of class $c\ge1$ and $\zeta_r(G)$ is
the $r$th term of the upper central series, with $\zeta_0(G)=1$.

Define $\flie(c)$ and $\glie(c)$ similarly for Lie rings, with
$\zeta_0(L)=0$. Since $[D_c(L),L]=\gamma_{c+1}(L)=0$ in class $c$,
we have $\glie(c)=0$.

It follows from the results of Gupta and Kuz'min~\cite[Lemma~4 and Theorem~5]{GK95} that
$f(c)-c\to\infty$ and $g(c)\to\infty$ as $c\to\infty$.

\begin{kourovka}[Mikhailov, Passi, 2006~\cite{Kour}]
\leavevmode
\par\noindent\textup{(a)} What is $f(3)$?
\par\noindent\textup{(b)} \textup{(Plotkin)} Is $f(c)<\infty$ for all $c\ge1$?
\par\noindent\textup{(c)} Is the growth of $f$ and $g$
polynomial, exponential, or intermediate?
\end{kourovka}

\begin{corollary}\label{kou}
The functions $f$ and $\flie$ take only finite values. We have $f(3)=\flie(3)=4$ and
\[
 f(2p-1)=\flie(2p-1)=p^2\quad(p\text{ prime}),\qquad
 f(c)\sim\flie(c)\sim\frac{c^2}{4}.
\]
Moreover, $g(1)=0$ and $g(c)=\lfloor(c-2)/4\rfloor$ for $c\ge2$.
\end{corollary}

Plotkin~\cite[p.~196]{Plotkin} denoted $f(c)+1$ by $\psi(c)$ and observed that
Rips's example rules out the expected equality $\psi(c)=c+1$ already for $c=3$.
We obtain $\psi(3)=5$ and $\psi(c)\sim c^2/4$.

A recent paper~\cite[Theorem~A]{Fifth} posted on \href{https://github.com/madoka-wizard/fifth-dimension-subgroup/blob/a41099a06e2b1784ea276223709814da94b0fb93/paper/fifth-dimension-subgroup.pdf}{GitHub}
gives a negative answer to Rips's question~\cite[Problem~20.84]{Kour}
of whether there exists a nilpotent group of class~$3$ with $D_5(G)\ne1$.

\smallskip\noindent\textbf{Corollary (Rips's conjecture).}
\emph{For every group $G$ we have}
\[
 D_5(G)\le\gamma_4(G).
\]
\emph{This follows immediately from Theorem~\ref{pair} with $a=b=2$.
If $G$ is nilpotent of class~$3$, then $\gamma_4(G)=1$ and hence $D_5(G)=1$.}

\subsection*{Notation}
For $x,y\in G$ and $H\le G$, put
\[
 [x,y]\df x^{-1}y^{-1}xy,\qquad
 [H,{}_0G]\df H,\qquad
 [H,{}_{r+1}G]\df[[H,{}_rG],G]\quad(r\ge0).
\]
For a Lie subring $H\subseteq L$, define $[H,{}_rL]$ similarly.
In both groups and Lie rings we put
\[
 [x_1,\ldots,x_s]\df[[x_1,\ldots,x_{s-1}],x_s]\quad(s\ge3).
\]

To compute $g(c)$, we determine when $[D_c(G),{}_rG]=1$
holds for all groups of class $c$.
Gupta and Kuz'min~\cite[Theorems~5 and~7]{GK92} proved that the subgroup $D_n(G)/\gamma_{n+1}(G)$ is abelian for all $n$ and central in $G/\gamma_{n+1}(G)$
for $n=4$. In particular, $[D_4(G),G]=\gamma_5(G)$.

\begin{theorem}\label{comm}
Let $n\ge1$ and $r\ge0$. The equality
\[
 [D_n(G),{}_rG]=\gamma_{n+r}(G)
\]
holds for all groups $G$ if and only if $n\le2r+3$.
If $n>2r+3$, there is a finite $2$-group for which this equality fails.
\end{theorem}

In particular, $[D_5(G),G]=\gamma_6(G)$ for all groups.
For Lie rings, the equality
$[D_n(L),L]=\gamma_{n+1}(L)$ implies by induction that $[D_n(L),{}_rL]=\gamma_{n+r}(L)$ for all $n,r\ge1$.

Gupta and Kuz'min~\cite[Theorem~1, p.~192]{GK95} constructed a group $G$
whose commutator subgroup is nilpotent of class~$3$ and in which $[D_n(G),G]\not\le\gamma_n(G)$ for some $n$.

\begin{corollary}[Answers to two questions of Gupta and Kuz'min]\label{gk}
\leavevmode
\par\noindent\textup{(i)} The least $n$ for which there exists a group $G$ with $[D_n(G),G]\not\le\gamma_n(G)$ is~$8$.
\par\noindent\textup{(ii)} For $n=8$ one may take a finite $2$-group of class~$7$ whose commutator subgroup has class~$2$.
\end{corollary}

To prove the inclusions~\eqref{ab}, we construct in \S\,\ref{partitions}
a retraction of the module of ordered set partitions onto the submodule of linear orders.
In \S\S\,\ref{magnus} and~\ref{lierings} we apply it to
the group ring and the universal enveloping algebra, respectively.
Both constructions in Theorem~\ref{pair} use the same multilinear
form from \S\,\ref{form}. Lemma~\ref{shift} reduces both realizations in
Theorem~\ref{classification} to the tensor relations in \S\,\ref{realization}.

\section{Reduction to the main lemma}

By functoriality of $D_n$, it suffices to check the inclusion $[D_n(G),{}_rG]\le\gamma_{c+1}(G)$
for $G/\gamma_{c+1}(G)$. The same holds for Lie rings when $r=0$.

\begin{lemma}\label{key}
{\rm(i)} Let $n\ge1$, $r\ge0$ and $c<n+r$. If $\gamma_{c+1}(G)=1$ and $[D_n(G),{}_rG]\ne1$, then
$c+1=h+q(r+1)$ and $n\le qh$ for some $h\ge1$ and $q=p^k$, where $p$ is prime and $k\ge1$.

\noindent{\rm(ii)} Let $p$ be a prime, $h\ge1$ and $r\ge0$. There exists a finite $p$-group $G$
of class $h+p(r+1)-1$ with $[D_{ph},{}_rG]\ne1$.
If $p=2$ and $r\ge1$, one can choose $G$ so that its commutator subgroup has class~$2$.

\noindent{\rm(iii)} For Lie rings, part~{\rm(i)} holds when $r=0$
under the hypotheses $\gamma_{c+1}(L)=0$ and $D_n(L)\ne0$.
For each prime $p$ and each $h\ge1$, there exists a finite Lie ring $L$
of class $h+p-1$ whose additive group is a $p$-group
and for which $D_{ph}(L)\cap\gamma_{h+p-1}(L)$ contains an element of order $p$.
\end{lemma}

\begin{proof}[Proof of Theorem~\ref{pair}]
Let $r=0$ and $c=a+b-1\le ab$. If either inclusion in~\eqref{ab} fails, Lemma~\ref{key}\,{\rm(i), (iii)} gives
$0<qh-ab=(q-a)(b-q)$, whence $a<q<b$. Then $q\mid\ell(b-1)$
but $q\nmid\ell(a)$, contrary to the hypothesis.
The second assertion follows from parts~{\rm(ii), (iii)} with $h=a+b-p$.
\end{proof}

\begin{proof}[Proof of Corollary~\ref{kou} for $f$ and $\flie$]
For either function $F$, the bound~\eqref{bound} gives
$F(c)\le\lfloor(c+1)^2/4\rfloor$. With $a=b=p$, the examples in Theorem~\ref{pair}
give $F(2p-1)=p^2$. Taking direct products shows that both functions are nondecreasing.
For the largest prime $p\le(c+1)/2$ (where $c\ge3$),
we have $p^2\le F(c)\le(c+1)^2/4$, and the prime number theorem gives $p\sim c/2$.
\end{proof}

\begin{proof}[Proof of Theorem~\ref{comm}, Corollary~\ref{gk} and the formula for $g$]
Let $0\le t\le r$ and $c\df n+t-1$. For $h=n+t-q(r+1)$ we have
\[
 n\le qh\quad\Longleftrightarrow\quad
 r+1\le\frac{q-1}{q^2}n+\frac tq\le\frac n4+\frac t2
 \qquad(q\ge2).
\]
By Lemma~\ref{key}\,{\rm(i)}, the inclusion $[D_n,{}_rG]\le\gamma_{n+t}$
can fail only if $n+2t\ge4(r+1)$. In this case
part~{\rm(ii)} with $p=2$ and $h=n+t-2(r+1)\ge n/2$ gives a counterexample of class $c$,
since $D_{2h}(G)\le D_n(G)$.

Setting $t=r$ gives Theorem~\ref{comm}, since $\gamma_{n+r}\le[D_n,{}_rG]$.
For $t=0$, the inclusion $[D_n,{}_rG]\le\gamma_n$ holds for all groups if and only if
$n\le4r+3$. For $r=1$ and $n=8$, taking $p=2$ and $h=4$ in part~{\rm(ii)} gives $c=7$.
Setting $t=1$ and $n=c$ gives $g(c)\ge r\iff c\ge4r+2$ for $r\ge1$,
while $g(c)\ge0$ since $D_c\ge\gamma_c\ne1$.
\end{proof}

\section{The bialgebra of ordered set partitions}\label{partitions}
Fix a prime $p$ and let $S\df\Zloc$.
Let $H[J]$ be the free $S$-module on the ordered partitions
$w=(B_1|\cdots|B_m)$ of a finite set $J$ into nonempty blocks. Bijections act
on blocks elementwise. The unit is the empty partition $1\in H[\varnothing]=S$.

For functors $M,N$ from the groupoid of finite sets and bijections to the category
of $S$-modules, put
\[
 (M\otimes N)[J]\df\bigoplus_{J=A\sqcup B}M[A]\otimes_S N[B].
\]
Multiplication in $H$ is concatenation of ordered partitions of disjoint sets.
The components of the coproduct $\Delta_H$ and its iterates corresponding to $J=\bigsqcup_i A_i$
are given by $\Delta_{A_1,\ldots,A_l}(w)=\bigotimes_i w|_{A_i}$,
where $w|_A$ is obtained from $(B_1\cap A|\cdots|B_m\cap A)$ by deleting the empty sets.

Let $\Pi_b(J)$ be the set of partitions of $J$ into blocks of size $b$,
let $T_b[J]\subseteq H[J]$ be the submodule spanned by all orderings of their blocks,
and put $T\df T_1$. Identify $T_b[J]$ with $\bigoplus_{\pi\in\Pi_b(J)}T[\pi]$.
On $T_b$ we retain the multiplication and define the coproduct by
$\Delta_{T_b}(B)\df(B)\otimes1+1\otimes(B)$ on one-block partitions with $|B|=b$.

For a partition $\pi$ of $J$, let $q_\pi\colon J\to\pi$ be the canonical
surjection. For $x\in H[J]$, put $x_\pi\df c_\pi(x)$, where $c_\pi\colon H[J]\to H[\pi]$ is the linear map given by
\[
 c_\pi(w)\df
 \begin{cases}
 (q_\pi B_1|\cdots|q_\pi B_m),&\text{if $\pi$ refines $\{B_1,\ldots,B_m\}$},\\
 0,&\text{otherwise}.
 \end{cases}
\]

\begin{lemma}\label{pol}
There exists a natural $S$-linear retraction $\Phi\colon H\to T$
with the following property. For $b=p^k$, $k\ge1$, and $d\ge1$, put
\[
 \xi_b(x)\df\sum_{\pi\in\Pi_b(J)}\Phi_\pi(x_\pi),\quad
 \rho_b\df(\id\otimes\xi_b)\Delta_H,\quad
 C_d[J]\df\{x\in H[J]\mid\rho_b(x)=x\otimes1\ \forall b=p^k>d\}.
\]
Then $C\df C_1$ is a subbialgebra of $H$, and $\Phi|_C\colon C\to T$ is a morphism of bialgebras.
\end{lemma}
\begin{proof}
We construct $\Phi_J$ by induction on $|J|$. For $|J|\le1$, put $\Phi_J\df\id$.
In degrees $\le |J|$ the maps $\xi_b$ are already defined, since $|\pi|=|J|/b$.

For $x\in C_d$ and $b>d$ we have $(\mathrm{id}\otimes\rho_b)\Delta_H x=\Delta_H x\otimes1$.
By cocommutativity, $\Delta_H C_d\subseteq(H\otimes C_d)\cap(C_d\otimes H)=C_d\otimes C_d$,
since $H[J]/C_d[J]$, being a submodule of a free $S$-module, is free.

In the same range of degrees we proceed by descending induction on $b=p^k>1$, starting with $C_b=H$ for $b\ge|J|$.
Suppose that $C_b$ is a subalgebra and let $x\in C_b[J]$, $\pi\in\Pi_b(J)$.
For $\pi=\alpha\sqcup\beta$ and a partition $\sigma$ of the set $\beta$, put
$\widehat\sigma\df\{\bigcup D\mid D\in\sigma\}$. By definition,
\[
 \Delta_{\alpha,\beta}c_\pi
 =(c_\alpha\otimes c_\beta)\Delta_{\bigcup\alpha,\,\bigcup\beta},
 \qquad c_\sigma c_\beta=c_{\widehat\sigma},
\]
where we identify $\sigma$ and $\widehat\sigma$ via the canonical bijection.
For $\beta\ne\varnothing$ and $\sigma\in\Pi_a(\beta)$, $a=p^i>1$,
the component of $\rho_a(x_\pi)$ in $H[\alpha]\otimes T[\sigma]$ is obtained
by applying $c_\alpha\otimes\id$ to the component of $\rho_{ab}(x)$
in $H[\bigcup\alpha]\otimes T[\widehat\sigma]$ and hence vanishes.
Thus $x_\pi\in C[\pi]$.
For $J=A\sqcup B$, $u\in H[A]$, $v\in H[B]$, we have
$(uv)_\pi=u_{\pi_A}v_{\pi_B}$ if $\pi=\pi_A\sqcup\pi_B$ with
$\pi_A\in\Pi_b(A)$, $\pi_B\in\Pi_b(B)$, and $(uv)_\pi=0$ otherwise.
It follows by induction that $\xi_b\colon C_b\to T_b$ is a morphism of bialgebras.
Since $T_b\subseteq C_b$ and $\rho_b|_{T_b}=\Delta_{T_b}$,
multiplication and $\rho_b$ make $C_b$ a right Hopf module over $T_b$
whose subalgebra of coinvariants is $C_{b/p}$.
By the fundamental theorem of Hopf modules, the multiplication map $C_{b/p}\otimes T_b\to C_b$
is an isomorphism. Indeed, put $Q_b\df\mu(\id\otimes\mathcal S_b)\rho_b$,
where $\mu$ is multiplication and $\mathcal S_b$ is the antipode of $T_b$. The antipode identities give
$\rho_b Q_b(x)=Q_b(x)\otimes1$ and show that the inverse is $(Q_b\otimes\id)\rho_b$.

Thus multiplication identifies $H$ and $C\otimes U$ as left $C$-modules,
where $U\df T_p\otimes T_{p^2}\otimes\cdots$.
Let $P\df\id_C\otimes\varepsilon_U\colon H\to C$,
let $V\subset H$ be the submodule spanned by the one-block partitions, and use the subscript $+$
for the sum of the components of positive degree. Splitting off the last block of each partition gives
$H_+\simeq C\otimes UV$ and $U_+\subseteq UV$. Hence
\[
 C_+\simeq H_+/CU_+\simeq C\otimes(UV/U_+),\qquad cPw\longleftrightarrow c\otimes\bar w.
\]
Induction on the degree shows that $C$ is freely generated as an algebra by the elements
$Pw$, where $w$ ranges over the basis words in $UV$ that do not belong to $U$.

We extend $\Phi$ multiplicatively from these generators to $C$, and then to $H$ by
the formula $\Phi\df(\Phi|_C)P$. Its restriction to $T$ is the identity, since
the singleton blocks are among the generators.
Choose one representative $w=(B_1|\cdots|B_m)$ from each orbit under bijections.
For $x=Pw$, $|J|>1$, we seek $y=\Phi_J(x)$ satisfying
\[
 \Delta_{\mathbf A}y=D_{\mathbf A},\qquad
 D_{\mathbf A}\df\Big(\bigotimes_i\Phi_{A_i}\Big)\Delta_{\mathbf A}x
 \quad(\mathbf A=(A_1,\ldots,A_l),\ l\ge2,\ A_i\ne\varnothing).
\]
By induction, the $D_{\mathbf A}$ are compatible with refinements and permutations of the blocks.
Let $\Gamma\df\prod_i\mathfrak S_{B_i}$ be the stabilizer of $w$.
The unnormalized complete polarization map in the variables $z_i$
\[
 f\longmapsto
 \Bigl[\prod_{a\in J}t_a\Bigr]\,
 f\Bigl(\sum_{a\in B_1}t_a a,\ldots,\sum_{a\in B_m}t_a a\Bigr)
\]
identifies the component of multidegree $(|B_i|)_i$ of the algebra
$S\langle z_1,\ldots,z_m\rangle$ with $T[J]^\Gamma$, since it sends
words to orbit sums. Here the $t_a$ are commuting variables,
$a$ denotes a singleton block, and square brackets denote coefficient
extraction. With $\Delta z_i=z_i\otimes1+1\otimes z_i$, the map
$\Delta_{\mathbf A}$ corresponds to the component of the iterated coproduct
with multidegree matrix $(|B_i\cap A_j|)_{i,j}$. This matrix determines
the $\Gamma$-orbit of $\mathbf A$, and $D_{\mathbf A}$ is invariant under
$\prod_{i,j}\mathfrak S_{B_i\cap A_j}$.

For an ordered PBW monomial $e^\alpha\df\prod_e e^{\alpha_e}$ in the elements of
a Hall basis, put $|\alpha|\df\sum_e\alpha_e$, $\alpha!\df\prod_e\alpha_e!$. Then
the coefficient of $\bigotimes_i e^{\beta_i}$ in $D_{\mathbf A}$ has the form
$u_\alpha\alpha!/\prod_i\beta_i!$, where $\alpha=\sum_i\beta_i$ and $u_\alpha\in\Q$.
Indeed, refining the decomposition so that each tensor factor is a single Hall basis element
multiplies this coefficient by $\prod_i\beta_i!$
and, by compatibility, gives a quantity depending only on $\alpha$.
No other monomials contribute, since the order of the Hall basis elements is preserved in each tensor factor.
Thus $y=\sum_{|\alpha|>1}u_\alpha e^\alpha$ solves the system over $\Q$.

If $\alpha=\beta+\gamma$, $\beta,\gamma\ne0$, and the addition in each coordinate
involves no carries in base $p$, then
$\alpha!/(\beta!\gamma!)\in S^\times$, whence $u_\alpha\in S$.
Such a decomposition exists unless $e^\alpha=e^{p^k}$, $k\ge1$,
for a single Hall basis element $e$. In this case $p\mid |B_i|$ for all $i$.
Choose $\sigma\in\Gamma$ all of whose cycles have length $p$.
Let $\pi_i$ be the partition of $B_i$ into cycles, $\pi\df\bigsqcup_i\pi_i$,
$A_1$ a transversal of $\pi$, and $A_j\df\sigma^{j-1}A_1$, $1\le j\le p$. Identifying each $A_j$ with $\pi$, we obtain for $\lambda\in T[\pi]^*$
\[
 (\lambda\Phi)^{\otimes p}\Delta_{\mathbf A}x
 \equiv\lambda\Phi_\pi(x_\pi)=0\pmod p.
\]
Since $\sigma x=x$, orbits of length $p$ contribute zero modulo $p$. The blocks of the fixed words are
unions of cycles, and the restrictions to the $A_j$ coincide. It remains to note that $t^p\equiv t\pmod p$ for $t\in S$ and that $\Phi_\pi(x_\pi)=0$ by the $T[\pi]$-component of the equality $\xi_p(x)=0$.

The PBW coordinate functional corresponding to $e^{p^{k-1}}$ on $T[\pi]^{\prod_i\mathfrak S_{\pi_i}}$
extends to a functional $\lambda$ on $T[\pi]$, since the orbit sums
are part of a basis of $T[\pi]$. Thus $u_\alpha(p^k)!/((p^{k-1})!)^p\in pS$.
Since $v_p((p^k)!/((p^{k-1})!)^p)=1$, we obtain $u_\alpha\in S$.
The $\Gamma$-invariance of $y$ ensures that $\Phi(P\tau w)\df\tau y$ is well defined
for every bijection $\tau$.
By multiplicativity, $\Delta_T\Phi=(\Phi\otimes\Phi)\Delta_H$ on $C$.
\end{proof}

\subsection*{Primitivity of the coefficients}
For a bialgebra $A$ with counit $\varepsilon$, we write
\[
 \Prim(A)\df\{u\in A\mid\Delta u=u\otimes1+1\otimes u\},\qquad
 \Gr(A)\df\{g\in A\mid\Delta g=g\otimes g,\ \varepsilon(g)=1\}
\]
for the sets of primitive and group-like elements, respectively.
For a free module $M$ over $\Z$ or $S$, let $\LL(M)$ be the free
Lie algebra on $M$ and $\LL_j(M)$ its homogeneous component of degree $j$.
In $T(M)=U(\LL(M))$, with $\Delta_0 v\df v\otimes1+1\otimes v$ for $v\in M$,
we have $\Prim(T(M))=\LL(M)$. Indeed, for $|\alpha|>1$ and $\alpha_e>0$,
the coefficient of $e\otimes e^{\alpha-\mathbf1_e}$ in the coproduct of
$\sum_\alpha u_\alpha e^\alpha$ is $\alpha_e u_\alpha$. Thus for a primitive
element we have $u_\alpha=0$ whenever $|\alpha|>1$.

Let $(K)_{\rm ass}$ and $(K)_{\rm Lie}$ be the ideals generated by a submodule
$K\subseteq M$ in $T(M)$ and $\LL(M)$, respectively. By the PBW theorem,
$\LL(M)/(K)_{\rm Lie}$ embeds in its universal enveloping
algebra $T(M)/(K)_{\rm ass}$. Hence
\begin{equation}\label{lieideal}
 \LL(M)\cap (K)_{\rm ass}=(K)_{\rm Lie}.
\end{equation}

Let $A$ be a cocommutative Hopf algebra over $S$ with a filtration
$A=I[0]\supset I[1]=I\supseteq I[2]\supseteq\cdots$, where $I\df\ker\varepsilon$.
Suppose that $\Delta_A I[k]\subseteq\sum_{a+b=k}I[a]\otimes I[b]$
and that the modules $V_d\df I/I[d+1]$ are free. We filter $I^{\otimes l}$
by total weight. On the completed tensor algebra
$\HH\df\prod_{l\ge0} I^{\otimes l}$ we define a coproduct by
\[
 \Delta_{\HH}\letterof u\df\sum\letterof{u_{(1)}}\otimes\letterof{u_{(2)}},
 \qquad \Delta_Au=\sum u_{(1)}\otimes u_{(2)}.
\]
Here $\letterof u\df(\varepsilon(u),u-\varepsilon(u)1,0,\ldots)\in\HH$. The coproduct extends
by multiplicativity and continuity to a map into $\HH\widehat\otimes\HH$,
since the total length does not decrease. For $B\ne\varnothing$, let
$\delta_B\colon I\to I^{\otimes B}$ be the iterated coproduct
followed by projection onto $I$ in each tensor factor. It induces a map
$V_{|B|d}\to V_d^{\otimes B}$.

For $\Omega=\sum_l A_l$, $A_l\in I^{\otimes l}$, define
$X_J(\Omega)\in H[J]\otimes I^{\otimes J}$ by its coefficients
\[
 X_\varnothing(\Omega)\df A_0,\qquad
 [B_1|\cdots|B_l]X_J(\Omega)\df(\delta_{B_1}\otimes\cdots\otimes\delta_{B_l})A_l,
\]
identifying the tensor factors by their labels in $J$.
By coassociativity and multiplicativity of the coproduct, for
$J=U\sqcup W$ and any partition $\sigma$ of $J$ we have
\begin{equation}\label{split}
 \Delta_{U,W}X_J=(X_U\otimes X_W)\Delta_{\HH},\qquad
 c_\sigma X_J=\Big(\id\otimes\bigotimes_{D\in\sigma}\delta_D\Big)X_\sigma .
\end{equation}
The operators $\Delta_{U,W}$ and $c_\sigma$ act on $H[J]$. Moreover,
\[
 X_J(\Omega\Omega')=\sum_{J=U\sqcup W}X_U(\Omega)X_W(\Omega').
\]

\begin{lemma}\label{coefs}
Let $c\ge1$ and $r\ge0$. For $1\le j\le c/(r+1)$ choose positive integers $d_j$ such that
\[
 d_j\ge c+1-j(r+1),\qquad s d_j\le d_l\quad(s=p^i,\ i\ge0,\ sl\le j).
\]
For $J=\{1,\ldots,j\}$ and the projection $\pi_d\colon I\to V_d$, put
\[
 \lambda_j(\Omega)\df[1|\cdots|j]\,
 (\Phi_J\otimes\pi_{d_j}^{\otimes j})X_J(\Omega).
\]
If $\Omega\in\Gr(\HH)\cup\Prim(\HH)$ and $\lambda_l(\Omega)=0$ for $1\le l<j$,
then $\lambda_j(\Omega)\in\LL_j(V_{d_j})$.
For $\Omega,\Omega'\in\Gr(\HH)$ satisfying the same conditions,
$\lambda_j(\Omega\Omega')=\lambda_j(\Omega)+\lambda_j(\Omega')$.
If $\lambda_j(\Omega)=0$ for all such indices, then $A_j$ has weight at least $c+1-jr$ for every $j\ge1$.
\end{lemma}
\begin{proof}
Let $d\df d_j$, $\bar X_B\df(\id\otimes\pi_d^{\otimes B})X_B(\Omega)$.
By naturality of $\Phi$, the coefficient $\lambda_l(\Omega)$ determines all
the coefficients of $\Phi_B\bar X_B$ for $|B|=l\le j$, since $d_l\ge d$.
For $\varnothing\ne B\subseteq J$ and $s=p^i>1$, \eqref{split} gives
\[
 \xi_s\bar X_B=\sum_{\sigma\in\Pi_s(B)}
 \Big(\Phi_\sigma\otimes\bigotimes_{D\in\sigma}(\pi_d^{\otimes D}\delta_D)\Big)X_\sigma(\Omega)=0,
\]
since $sd\le d_{|\sigma|}$ and $\lambda_{|\sigma|}(\Omega)=0$.
For $B=U\sqcup W$, $U,W\ne\varnothing$, the first identity in~\eqref{split}
gives $\Delta_{U,W}\bar X_B=\bar X_U\otimes\bar X_W$ for $\Omega\in\Gr(\HH)$
and $\Delta_{U,W}\bar X_B=0$ for $\Omega\in\Prim(\HH)$.
Hence $\rho_s\bar X_B=\bar X_B\otimes1$ and
$\bar X_B\in C[B]\otimes V_d^{\otimes B}$ since $V_d$ is free.
By Lemma~\ref{pol} and the equalities $\Phi_B\bar X_B=0$ for $0<|B|<j$, this
implies the formula for $\lambda_j(\Omega\Omega')$ and the equality
$\Delta_{U,W}\Phi_J\bar X_J=0$ for $J=U\sqcup W$, $U,W\ne\varnothing$.

For $U=\{1,\ldots,u\}$, the coefficient of
$(1|\cdots|u)\otimes(u+1|\cdots|j)$ in $\Delta_{U,W}\Phi_J\bar X_J$
is, by naturality of $\Phi$, the component of bidegree $(u,j-u)$ in $\Delta_0\lambda_j(\Omega)$.
Thus $\lambda_j(\Omega)\in\Prim(T(V_d))\cap V_d^{\otimes j}=\LL_j(V_d)$.

If $\lambda_j(\Omega)=0$ for all such indices, then before projection the corresponding coefficient
lies in the kernel of $I^{\otimes j}\to V_d^{\otimes j}$ and has weight $\ge d+j\ge c+1-jr$.
Since $\Phi|_T=\id$, it differs from $A_j$ by a sum of images of $A_l$, $l<j$,
under filtration-preserving maps. The claim follows by induction
on $j$, since $j(r+1)>c$ implies $j\ge c+1-jr$.
\end{proof}

\section{Weights in the Magnus expansion}\label{magnus}
We prove Lemma~\ref{key}\,{\rm(i)}. For $j\ge0$, define a filtration of $\Z[\gamma_{j+1}(G)]$ by
\[
 W_m(j)\df\Big\langle\prod_i(y_i-1)\ \Big|\ y_i\in\gamma_{j+a_i},\
 a_i\ge1,\ \sum_i a_i\ge m\Big\rangle_{\Z},\qquad W_m(0)=\Delta^m.
\]
The linear extension $C_g$ of the map $z\mapsto[z,g]$ satisfies
$C_gW_m(j)\subseteq W_m(j+1)$. Indeed, for $y\in\gamma_{j+a}$, with
$z^y\df y^{-1}zy$, the identity
\[
 C_g(u(y-1))=(C_gu)^y([y,g]-1)+(C_gu)^y-C_gu
\]
gives the assertion by induction on the number of factors, since
$[y,g]-1\in W_a(j+1)$ and $v^y-v\in W_{l+a}(j+1)$ for $v\in W_l(j+1)$
by the identity $z^y-z=z([z,y]-1)$.

Choose $1\ne w=[x,g_1,\ldots,g_r]$ with $x\in D_n$ and a prime $p$ such that
$w^e\ne1$ whenever $p\nmid e$. Then $w-1\in W_n(r)$.
Write $w-1$ as an integral linear combination of the generators of $W_n(r)$.
To each occurrence of $y_i$ assign a free generator $s_i$ of weight $a_i$.
Let $F$ be the free group on the $s_i$, and define $\pi\colon F\twoheadrightarrow
P\df\langle y_i\rangle\le G$ by $\pi(s_i)\df y_i$. Then $w\in P$.

Let $S\df\Zloc$, $I\df\Delta_S(F)$, and let $I[k]$ be the ideal generated by the products
$(s_{i_1}-1)\cdots(s_{i_l}-1)$ with $\sum_j a_{i_j}\ge k$.
By the Magnus expansion, $V_d=I/I[d+1]$ is free over $S$ with a basis consisting
of the nonempty products of weight $\le d$.
For $B_d\df\pi(I)/\pi(I[d+1])$, we have
$\ker(V_d\to B_d)=\langle g-g'\mid\pi(g)=\pi(g')\rangle_S$
and $w-1=0$ in $B_d$ for $d<n$.

For a group $K$, let $K^\sharp$ be the free group on the symbols $[g]$,
$g\in K\setminus\{1\}$, and set $[1]\df1$. Then $\pi$ induces a homomorphism
$\pi^\sharp\colon F^\sharp\to P^\sharp$. Apply Lemma~\ref{coefs} to $A=S[F]$ with
$\Delta_A(g)=g\otimes g$. The coproduct preserves the filtration since
$\Delta_A(s-1)=(s-1)\otimes s+1\otimes(s-1)$.
We identify $F^\sharp$ with its image under the Magnus embedding
\[
 F^\sharp\hookrightarrow\Gr(\HH),\qquad
 [g]\longmapsto1+\letterof{x_g}=\letterof g,\qquad x_g\df g-1.
\]

Suppose that no such $q,h$ exist. For $1\le j\le c/(r+1)$, set
\begin{equation}\label{cutoffs}
 q_j\df p^{\lfloor\log_p j\rfloor},\qquad d_j\df\lfloor(n-1)/q_j\rfloor.
\end{equation}
Then $q_j(c+1-q_j(r+1))<n$ (for $q_j=1$ this follows from $c<n+r$), whence
$d_j\ge c+1-j(r+1)$. If $s=p^i$, $i\ge0$, and $sl\le j$, then $sq_l\le q_j$,
so $sd_j\le d_l$.

Let $M_1\df F^\sharp$, $M_{j+1}\df\ker(\lambda_j|_{M_j})$.
By Lemma~\ref{coefs}, at each step $\lambda_j\colon M_j\to\LL_j(V_{d_j})$
is a homomorphism. For $R\in\gamma_j(F^\sharp)$ we have $A_l(R)=0$ for $0<l<j$,
so $R\in M_j$ and $\lambda_j(R)=\overline{A_j(R)}$.

Start with $\Omega=[u]$, where $\pi(u)=w$. In passing from $M_j$ to $M_{j+1}$,
we maintain the condition $\pi^\sharp(\Omega)=[w]^e$, $p\nmid e$.
Let $d\df d_j$, $L\df\lambda_j(\Omega)$. All coefficients of
$(\id\otimes\pi^{\otimes J})X_J(\Omega)$ are scalar multiples of $(w-1)^{\otimes J}$
since $\delta_B(w-1)=(w-1)^{\otimes B}$.
Since $d<n$, the image of $L$ in $B_d^{\otimes j}$ is zero. Thus, by~\eqref{lieideal},
$L$ lies in the Lie ideal generated by $\ker(V_d\to B_d)$.
For some $m\ge1$ with $p\nmid m$, the element $mL$ is an integral linear
combination of Lie brackets with one entry of the form $g-g'$, where $\pi(g)=\pi(g')$,
and all other entries of the form $x_v$.
Replacing these entries by $[g][g']^{-1}$ and $[v]$, respectively, and the Lie brackets by group commutators,
we obtain $R\in\gamma_j(F^\sharp)\cap\ker\pi^\sharp$ with $\lambda_j(R)=mL$.
Then $\Omega^mR^{-1}\in M_{j+1}$ and $\pi^\sharp(\Omega^mR^{-1})=[w]^{em}$.

By Lemma~\ref{coefs}, the resulting $\Omega$ has the property that $A_j$ has weight at least $c+1-jr$
for every $j\ge1$. Let $E\twoheadrightarrow G$ be an epimorphism from a free
group $E$. Choose a lift $\eta\colon F\to E$ of the homomorphism $F\to G$ such that
$\eta(s_i)\in\gamma_{a_i+r}(E)$. Then $\eta(I[k])\subseteq\Delta_S(E)^{k+r}$
for $k\ge1$. Thus each $A_j$ with $j\ge1$ maps into $\Delta_S(E)^{c+1}$ under evaluation,
and the image of $\Omega$ under $[g]\mapsto\eta(g)$ lies in
$E\cap(1+\Delta_S(E)^{c+1})=\gamma_{c+1}(E)$.
The equality follows from Magnus's theorem since $\Z[E]/\Delta(E)^{c+1}$
is free abelian on the Magnus monomials of degree at most $c$.
In $G$ this gives $w^e=1$, contrary to the choice of $p$.\qed

\section{Construction of a multilinear form}\label{form}
To prove Lemma~\ref{key}\,{\rm(ii)}, set
$n\df ph$, $c\df h+p(r+1)-1$, $S\df\Zloc$.
We construct a multilinear form in $p$ variables. This form $F$ is symmetric in its last $p-1$ arguments.
Commutators of length $p$ will correspond to the form $T\df F-F^{(12)}$,
where $(12)$ interchanges the first two arguments.

Let $|V|=2p-2$, $I\subset V$, $|I|=p-1$. For $J\subset V$ of cardinality $p-1$,
set $f(J)\df u_{|J\cap I|}$, where $u_0\df0$ and
$(p-1-b)u_{b+1}+(b+1)u_b=1$ for $0\le b\le p-2$.
Then $u_b\in S$, and for $|A|=p-2$ the substitution $b=|A\cap I|$ gives
$\sum_{j\notin A}f(A\cup\{j\})=1$.

For a basis $(h_i)_{i\in V}$ of $S^V$, set
$h_*\df\sum_i h_i$, $h_J\df(h_j)_{j\in J}$.
Define $F_0(h_i,h_J)\df f(J)$ for $i\notin J$, $|J|=p-1$,
and set $F_0=0$ on tuples of basis vectors with repeated entries.
For $i\in J$ we have $F_0(h_i,h_*,h_{J\setminus\{i\}})=1-f(J)$.
Thus, on any permutation of $(h_*,h_*,h_A)$ with $|A|=p-2$, the value of $F_0$
is $\sum_{j\notin A}(1-f(A\cup\{j\}))=p-1$.
It follows by multilinearity that $T_0\df F_0-F_0^{(12)}$ vanishes on all
tuples drawn from $(h_i)_{i\in V\cup\{*\}}$ with repeated entries and that
$F_0(h_*^{[p]})=(p-1)!\binom{2p-2}{p-2}\in S^\times$.
Here and below, $x^{[a]}$ in a list of arguments denotes $a$ occurrences of $x$.

\smallskip\noindent\emph{Extension of the form.}
Let $W\df (V\cup\{*\})\times\{1,\ldots,p\}$, and let $\sigma_1,\ldots,\sigma_\nu$
be all unordered pairs of elements of $W$ with distinct first coordinates.
For $w\in W$, put $L_w\df\{s:w\in\sigma_s\}$.
Start with $d_{(i,a)}=h_i$. At step $s$, with $\sigma_s=\{u,v\}$, adjoin
two basis vectors $e_{u,s},e_{v,s}$. For $A\subseteq\sigma_s$, let $\pi_A$
fix the previous module pointwise and send $e_{w,s}$ to $-d_w$ if $w\in A$ and to zero otherwise.
Set
\[
 F_s\df\pi_{\{u\}}^*F_{s-1}+\pi_{\{v\}}^*F_{s-1}-\pi_{\{u,v\}}^*F_{s-1}
\]
and replace $d_w$ by $d_w+e_{w,s}$ for $w=u,v$.
Each of the three maps sends each new $d_w$ to its previous value or to zero
and sends at least one of $d_u,d_v$ to zero.
By induction, $F_s-F_s^{(12)}$ vanishes whenever two of its arguments are
$d_w,d_{w'}$, where $w,w'$ have the same first coordinate or $\{w,w'\}=\sigma_j$ for some $j\le s$.

Choose positive integers $t_s>4n+\sum_{j<s}t_j$, $k>4n+(p+1)t_\nu$.
Let $q\df p^k$, $N\df pk+2n+1$, $R\df\Z/p^N\Z$, $F\df D^*F_\nu$,
where $Dh_i=h_i$, $De_{w,s}=p^{t_s}e_{w,s}$. For $w=(i,a)$, put
\[
 c_w\df qh_i+\sum_{s\in L_w}p^{k-t_s}e_{w,s},\qquad C\df\langle c_w\mid w\in W\rangle_S .
\]
Since $Dc_w=qd_w$, we have $T(\ldots,C,\ldots,C,\ldots)=0$.

The form $F_s$ extends $F_{s-1}$ and vanishes on any tuple of basis vectors in which
one of the two new vectors occurs at least once and the other does not occur.
Thus $F(e_{w,s}^{[p]})=0$, and every nonzero value of $F$ on a tuple of basis vectors
with largest index $s$ is divisible by $p^{2t_s}$.
Hence the reduction of $F$ modulo $p^N$ induces a form on
$E\df R^V\oplus\bigoplus_{w,\,s\in L_w}(R/p^{N-2t_s}R)e_{w,s}$.
We continue to denote the induced forms and the image of $C$ by $F,T,C$, respectively.

\section{From weights to the lower central series}\label{construction}
Let $H$ be a group or a Lie ring. In the first case, put $\delta x\df x-1\in\Z[H]$
and in the second $\delta x\df x\in U(H)$. For an $N$-series $H=H_1\supseteq H_2\supseteq\cdots$,
i.e., a series of subgroups or ideals satisfying $[H_i,H_j]\subseteq H_{i+j}$, put
\[
 \Lambda_l(H)\df\big\langle\delta x_1\cdots\delta x_s\mid x_j\in H_{i_j},\
 \textstyle\sum_j i_j\ge l\big\rangle_{\Z},\qquad
 D_l^H\df\{x\in H\mid\delta x\in\Lambda_l(H)\}.
\]
If $H_i=\gamma_i(H)$, then $D_l^H=D_l(H)$.
A family of generators with positive integer weights determines an $N$-series in which
$H_i$ is generated by all commutators or Lie brackets of total weight $\ge i$,
with arbitrary bracketing, including expressions of length one.
For Lie rings we take the additive subgroup so generated. For groups we also
allow the inverses of the generators, with the same weights. An element may have several weights.
In the definition of $\Lambda_l(H)$ it suffices to take the $x_j$ from this family,
together with their inverses in the group case, in view of the group ring identities
$xy-1=(x-1)y+y-1$, $[x,y]-1=x^{-1}y^{-1}(xy-yx)$ and the identity $[x,y]=xy-yx$ in $U(H)$.

\begin{lemma}\label{shift}
Let $H$ be a finite $p$-group or a finite Lie ring whose additive group is a
$p$-group, and suppose that $H_{c+1}$ is trivial for some $c\ge1$. Then
$H$ embeds in a finite group or Lie ring $K$ of the same type
such that $H\subseteq B\trianglelefteq K$ and there is a retraction
$\rho\colon B\to H$ satisfying, for $l\ge2$,
\[
 H_l\subseteq\gamma_l(K)\subseteq B,\qquad D_l^H\subseteq D_l(K)\subseteq B,
 \qquad \rho\gamma_l(K)=H_l,\qquad \rho D_l(K)=D_l^H.
\]
Moreover, $\gamma_{c+1}(K)$ is trivial.
\end{lemma}
\begin{proof}
In the group case choose a power $Q$ of $p$ such that $\exp(H)\mid\binom Qj$
for $1\le j<c$. In the group of functions from $\Z/Q\Z$ to $H$ put
\[
 v[j](t)\df v^{\binom tj}\quad(v\in H_i,\ 0\le j<i\le c),\qquad
 B\df\langle v[j]\rangle,\qquad K\df B\rtimes\langle\tau\rangle,
\]
where $\tau$ has order $Q$ and $(\tau^{-1}a\tau)(t)=a(t+1)$.
By Vandermonde's identity, $v[j]$ is well defined on $\Z/Q\Z$.
Identify $H$ with the subgroup of constant functions and put $\rho(a)\df a(0)$.
Assigning weight $i-j$ to the generators $v[j]$, we have $\rho(B_l)=H_l$ and $B_{c+1}=1$,
since $v[j](t)\in H_i$. From $[v[j],\tau]=v[j-1]$ for $j>0$
and $[v[0],\tau]=1$ we obtain $v[j]=[v[i-1],{}_{i-1-j}\tau]$, whence
$B_l\subseteq\gamma_l(K)$. The shift fixes the generators
of the associated graded Lie ring $\bigoplus_l B_l/B_{l+1}$,
so $[B_l,\tau]\subseteq B_{l+1}$.

In the Lie ring case take the divided power algebra over $\Z$ with basis
$t^{[j]}$, $j\ge0$, multiplication $t^{[i]}t^{[j]}=\binom{i+j}i t^{[i+j]}$
and derivation $\partial t^{[j]}=t^{[j-1]}$, where $t^{[-1]}=0$.
In the tensor product of $H$ with this algebra put
\[
 B_l\df\bigoplus_{j\ge0} H_{l+j}t^{[j]},\qquad B\df B_1,\qquad
 K\df B\rtimes(\Z/\exp(H)\Z)\tau,\qquad [\tau,u]\df\partial u.
\]
Here $\exp(H)$ is the exponent of the additive group. The projection $\rho$ onto
the constant term satisfies $\rho B_l=H_l$. We have $[B_l,B_m]\subseteq B_{l+m}$,
$\partial B_l=B_{l+1}$ and $B_{c+1}=0$.

In both cases $K/B$ is generated by the image of $\tau$ and $[B_l,K]\subseteq B_{l+1}$.
Thus $\gamma_l(K)=B_l$ for $l\ge2$, whence $D_l^H\subseteq D_l(K)$.
Projection onto $K/B$ gives $D_l(K)\subseteq B$.
Let $B$ act on $\Z[B]$ or $U(B)$ by left multiplication, and let $\tau$ act
by conjugation $a\mapsto\tau a\tau^{-1}$ or by the derivation, respectively.
Then $\delta x$ for $x\in K$ maps $\Lambda_j(B)$ into $\Lambda_{j+1}(B)$
for $j\ge0$, where $\Lambda_0(B)$ is the whole ring. For $\tau$ this follows from
$[B_j,\tau]\subseteq B_{j+1}$ and the multiplicativity of conjugation or the Leibniz rule.
For $x\in D_l(K)\subseteq B$ the image of the ring identity under $\delta x$
is $\delta x\in\Lambda_l(B)$, whence $\rho(x)\in D_l^H$.
\end{proof}

\subsection*{The group for the lower bound}
We return to the notation of \S\,\ref{form}.
For $x\in E$ and $g\colon E\to R$ define transformations of $E\times R$ by
\[
 L_g(z,u)\df(z,u+g(z)),\qquad s(x)(z,u)\df(z+x,u+f_x(z)),\qquad
 f_x(z)\df\sum_{a=1}^{p-1}\frac{F(x^{[a]},z^{[p-a]})}{a!(p-a)!}.
\]
Compositions are read from right to left. We identify $R$ with the subgroup of translations by constants in the second coordinate.
In the finite $p$-group $P\df\langle s(x),R\mid x\in E\rangle\le R^E\rtimes E$
the binomial theorem gives
\[
 s(x)^m=s(mx)L_{\beta(m)F(x^{[p]})},\qquad
 \beta(m)\df(m^p-m)/p!\in S\quad(m\in\Z).
\]
Writing $\partial_vg(z)\df g(z+v)-g(z)$, we have $[L_g,s(v)]=L_{\partial_vg}$,
$[s(x),s(y)]=L_g$, where
\[
 g(z)=\partial_y f_x(z)-\partial_x f_y(z)
 =\sum_{\substack{a+b+j=p\\a,b\ge1,\ j\ge0}}
 \frac{T(x,y,x^{[a-1]},y^{[b-1]},z^{[j]})}{a!\,b!\,j!}.
\]
Since $\deg g\le p-2$ and $\partial_{v_3}\cdots\partial_{v_p}g=T(x,y,v_3,\ldots,v_p)$,
we obtain $\gamma_{p+1}(P)=1$ and $[s(v_1),\ldots,s(v_p)]=T(v_1,\ldots,v_p)$.
It follows from $T(\ldots,C,\ldots,C,\ldots)=0$ that $[s(C),s(C)]=1$ and
$\partial_vg=0$ for $x,v\in C$. Hence
$H_C\df\{L_g\in P\mid\partial_vg=0\ \forall v\in C\}$ contains $[s(C),P]$,
and $\langle s(C),H_C\rangle$ is an abelian normal subgroup of $P$.

\smallskip\noindent\emph{Bound on the nilpotency class.}
Let $H\le P$ be generated by $s(h_i),s(e_{w,s}),s(c_w)$ and the elements of $R$.
Assign weights by
\[
 d(s(h_i))\df r+1\quad(i\in V),\qquad d(s(e_{w,s}))\df r+1,\qquad
 d(s(c_w))\df h+r,\qquad d(b)\df c\quad(b\in R).
\]
Since $R$ is central and the normal closure of $s(C)$ is abelian,
a nontrivial commutator of length $\ge2$ has at most one
entry of the form $s(c_w)^{\pm1}$, and all other entries have weight $r+1$.
Its weight is at most $p(r+1)+h-1=c$, whence $H_{c+1}=1$.
For the group $G$ obtained from Lemma~\ref{shift} we have
$Z_d\df\langle b[j]\mid b\in R,\ 0\le j\le d\rangle\le\gamma_{c-d}(G)$
for $0\le d<c$. Since $Z_0\ne1$, the class of $G$ is $c$.

Suppose that $p=2$ and $r\ge1$. Since $G'\le P^{\Z/Q\Z}$ and $\gamma_3(P)=1$, we have $\gamma_3(G')=1$.
For $i\in V\setminus I$, $j\in I$, the elements $s(h_i)[0]$ and $s(h_j)[0]$ lie in $G'$
and do not commute, since $T(h_i,h_j)=1$ in $R$.

\smallskip\noindent\emph{Elements of $\gamma_h(G)$.}
Let $m\df\binom tr$, $x_i\df s(h_i)[r]$ for $i\in V$,
$y_{w,s}\df s(e_{w,s})[r]$, $U_i\df\{i\}$, $U_*\df V$.
For $w=(i,a)$ put
\[
 P_w(d)\df\prod_{j\in U_i}x_j^{qd}\prod_{s\in L_w}y_{w,s}^{p^{k-t_s}d},
 \qquad E_w(d)\df s(c_w)[r]^{-d}P_w(d),
\]
with the factors taken in a fixed order. Choose $\lambda_1,\ldots,\lambda_{p-1}\in\Z$ such that
\[
 \sum_{d=1}^{p-1}\lambda_d d=1,\qquad
 \sum_{d=1}^{p-1}\lambda_d d^j\equiv0\pmod{p^N}\quad(2\le j<p).
\]
The matrix $(d^j)_{1\le j,d<p}$ is invertible over $R$, and the first equality can be achieved
by adding to $\lambda_1$ a multiple of $p^N$. Then
$a_w\df\prod_{d=1}^{p-1}P_w(d)^{\lambda_d}\in\gamma_h(G)$.

Indeed, write $c_w=\sum_l v_l$ in the order of the factors in $P_w(d)$,
where the $v_l$ range over the $qh_j$ and the $p^{k-t_s}e_{w,s}$. Since $F(v_l^{[p]})=0$,
for $\alpha\df dm$ we have $E_w(d)(t)=L_g$, where
\[
 g(z)=\sum_l f_{\alpha v_l}\Bigl(z+\alpha\sum_{j>l}v_j\Bigr)-f_{\alpha c_w}(z)
       -\beta(\alpha)F(c_w^{[p]}).
\]
In the difference of the first two terms, the coefficient of $\alpha$ vanishes since
$F(v,z^{[p-1]})$ is linear in $v$, and the coefficient of $\alpha^p$ is independent of $z$.
The polynomials $m^p$ and $\beta(dm)$ in $t$ map $\Z$ into $S$.
Their coefficients in the basis $\binom tj$, $0\le j\le pr$, lie in $S$,
since they are given by finite differences at zero. Modulo $Z_{pr}$ only the powers $d^j$
with $2\le j<p$ remain. Hence $\prod_d E_w(d)^{\lambda_d}\in Z_{pr}\le\gamma_h(G)$.
Since $s(c_w)[r]\in\gamma_h(G)$, we obtain $a_w\in\gamma_h(G)$.

\section{An element of the dimension subgroup}\label{element}
Let $A\df\Z[G]/\Delta^n$ and let $\rho\colon G\to A^\times$ be the canonical
homomorphism. Put $\delta v\df\rho(v)-1$ and denote by $\Delta A$ the image of $\Delta$ in $A$.
For $a\ge0$ write
\[
 P_a(t)\df(1+t)^{p^a}-1=p^atU_a(t),\qquad
 [t^j]U_a(t)=\frac{1}{j+1}\binom{p^a-1}{j}.
\]
Since $U_a\in\Z[1/p][t]$ and $v_p(j+1)\le j$, we have
$U_a(pt)\in1+t\Z[t]$. Thus $p^nU_a(t)^{-u}$ has integral coefficients
in degrees $<n$. Multiplying by this series modulo $t^n$, we obtain, for any ideal
$I$ with $I^n=0$,
\begin{equation}\label{ann}
 P_a(z)^u=0\quad\Longrightarrow\quad p^{au+n}z^u=0
 \qquad(z\in I,\ u\ge1).
\end{equation}
In expanding $\prod_j P_{a_j}(z_j)$, consider the summand obtained by choosing
degree $1+d_j$ in the $j$th factor, before collecting like terms.
Its coefficient has $p$-adic valuation at least $L-\sum_j d_j$,
where $L\df\sum_j a_j$, and at least $L$ if all $1+d_j<p$.

Let $B$ be the nonunital subring of $A$ generated by
$X_i\df\delta(x_i^q)$, $i\in V$, and $Y_{w,s}\df\delta(y_{w,s}^{p^{k-t_s}})$.
Since $F(h_i^{[p]})=F(e_{w,s}^{[p]})=0$, the orders of $x_i$ and $y_{w,s}$ divide
$p^N$ and $p^{N-2t_s}$, respectively.
For a product of length $p+1$ we have $L-n\ge(p+1)(k-t_\nu)-n\ge N+n$.
By~\eqref{ann} with $u=1$, the integer $p^{N+n}$ annihilates all $\delta x_i,\delta y_{w,s}$,
so $B^{p+1}=0$.

For $w=(i,a)$ the definition of $a_w$ and the equality $\sum_d\lambda_d d=1$
give $\delta a_w\in B\cap\Delta^h A$ and
$\delta a_w\equiv\sum_{j\in U_i}X_j+\sum_{s\in L_w}Y_{w,s}\pmod{B^2}$.
Since $ph=n$ and $B^{p+1}=0$, for $i\in V\cup\{*\}$ we have
\[
 0=\prod_{a=1}^p\delta a_{(i,a)}
 =\prod_{a=1}^p\Big(\sum_{j\in U_i}X_j+\sum_{s\in L_{(i,a)}}Y_{(i,a),s}\Big)
 =\Big(\sum_{j\in U_i}X_j\Big)^p .
\]
Indeed, $L_{(i,a)}\cap L_{(i,b)}=\varnothing$ for $a\ne b$, so that
in every term involving $Y$ the indices $s$ are distinct. Let $J$ be the set of these indices and $s_0=\max J$.
Then $\sum_{s\in J}t_s\le2t_{s_0}-4n-1$, whence
\begin{equation}\label{mixed}
 pk-\sum_{s\in J}t_s-n\ge N-2t_{s_0}+n.
\end{equation}
Thus the term vanishes by~\eqref{ann}.

Put $z_i\df\delta x_i$. Since $X_i^p=0$, it follows from~\eqref{ann} that $p^{pk+n}z_i^p=0$.
In the identity $P_N(z_i)=0$ the terms of degrees $p,\ldots,n-1$ are multiples of $p^{N-n}z_i^p$ and vanish.
The remaining sum has the form $p^Nz_i(1+u)$, $u\in\Delta A$, whence $p^Nz_i=0$.
Consider a summand of degree $<n$ in the expansion of $p^{2n+1}X_{i_1}\cdots X_{i_p}$.
If every chosen exponent is less than $p$, its coefficient is divisible by $p^N$.
Otherwise the coefficient is divisible by $p^{N-n}$ and the word contains $z_i^p$ for some $i$.
Thus $p^{2n+1}X_{i_1}\cdots X_{i_p}=0$.

By Jacobson's formula there is an integral linear combination
$J$ of left-normed brackets of length $p$ in $\Z\langle Z_i\mid i\in V\rangle$ such that
\begin{equation}\label{jacobson}
 J(Z_i)\equiv\Big(\sum_i Z_i\Big)^p-\sum_i Z_i^p\pmod p.
\end{equation}
Since $X_i^p=(\sum_iX_i)^p=0$, $J(X_i)$ is $p$ times an integral
linear combination of words of length $p$ in the $X_i$. Hence $p^{2n}J(X_i)=0$.
Let $w$ be the product of powers of commutators in the $x_i^q$ corresponding to $p^{2n}J$.
Since $[1+x,1+y]\equiv1+xy-yx\pmod{B^{i+j+1}}$ for $x\in B^i$, $y\in B^j$,
it follows from $B^{p+1}=0$ that $\delta w=p^{2n}J(X_i)=0$.

Regard $F$ as a linear form on $E^{\otimes_R p}$.
By symmetry, $F$ vanishes on the difference of any two tensors related
by a permutation of the last $p-1$ factors. Hence
\begin{equation}\label{evaluate}
 F([v_1,\ldots,v_p])=T(v_1,\ldots,v_p)\qquad(v_i\in E).
\end{equation}
Let $b\df p^{N-1}F(J(h_i\mid i\in V))$. By~\eqref{jacobson},
$F(J(h_i))\equiv F(h_*^{[p]})\ne0\pmod p$. Since $m^p\equiv m\pmod p$,
we have $w(t)=p^{2n}q^pm^p F(J(h_i))=bm$.
Thus $w=b[r]\in D_n(G)\cap Z_r$ has order $p$,
$w\in\gamma_{c-r}(G)$ and $[w,{}_r\tau]=b[0]\ne1$.
This proves Lemma~\ref{key}\,{\rm(ii)}.\qed

\section{The exponent of the dimension quotient}\label{upper}

Let $G=H_1\ge H_2\ge\cdots$ be an arbitrary $N$-series.
In the notation of \S\,\ref{construction},
$D_n^G=G\cap(1+\Lambda_n)$, where $\Lambda_n\df\Lambda_n(G)$.
Tahara~\cite[p.~173]{Tah} asked whether the exponent of
$D_n^G/H_n$ divides $(n-2)!$ for every finite group $G$
and every $n\ge3$.

\begin{proposition}\label{weightedexponent}
For any $N$-series of a group $G$ and any $n\ge3$, we have
\[
 (D_n^G)^{\ell(n-2)}\le H_n.
\]
\end{proposition}

Since $\ell(n-2)\mid(n-2)!$, this answers Tahara's question in the affirmative.

\begin{proof}
Put $c\df n-1$, $E\df\ell(c-1)$. For a free group $F$ with weights
assigned to its free generators, consider the Magnus expansion $\mu\colon x\mapsto1+X$,
where $X$ has the same weight as $x$. The map $uF_{j+1}\mapsto(\mu(u)-1)_j$
identifies $\bigoplus_j F_j/F_{j+1}$ with the free Lie ring $L$
in the tensor algebra $T$ on the generators $X$. Indeed, the composite
$L\twoheadrightarrow\bigoplus_j F_j/F_{j+1}\to T$ is the canonical embedding.
Thus $u\in F_j$ if and only if all components of
$\mu(u)-1$ of weight $<j$ vanish.

In the completion $\widehat T_{\Q}$ with respect to the weight filtration, put
$\Delta_*(1+X)\df(1+X)\otimes(1+X)$.
If $W\in\Gr(\widehat T_{\Q})$ and the components of $W$ of weight $\le d$
have integral coefficients, then they coincide with the corresponding components of
$\mu(P)$ for some $P\in F$. Indeed, the first nonzero component of
$W-1$ is primitive with respect to $\Delta_0$. If its weight is at most $d$,
it belongs to $L$ by~\S\,\ref{partitions}. Replacing $W$ by $W\mu(u)^{-1}$ for the corresponding
$u\in F$ increases the weight of the first nonzero component of $W-1$.

Let $x\in D_n^G$. Then $x\in H_2$, since the linear extension of
$G\to G/H_2$, with the quotient written additively, vanishes on $\Lambda_2$.
Choose in $F$ one free generator of weight $i$ for each occurrence of
an element of $H_i$ in an expression for $x-1\in\Lambda_n$ and one further generator $z$
of weight $2$ mapping to $x$. For the resulting homomorphism $\pi\colon F\to G$ we have
\[
 z-1\equiv\sum_i m_i(v_i-u_i)\pmod{\Lambda_n(F)},\qquad
 \pi v_i=\pi u_i,\quad m_i\in\Z,
\]
since such differences generate the kernel of $\Z[F]\to\Z[G]$.

For independent variables $X_i,Y_i$ of weight $1$, consider
\[
 W\df\exp Z,\qquad Z\df E\sum_i m_i\bigl(\log(1+Y_i)-\log(1+X_i)\bigr).
\]
With respect to $\Delta_*$ the series $Z$ is primitive, so $\Delta_*W=W\otimes W$.
Consider the substitutions
\[
 \varphi\colon (X_i,Y_i)\longmapsto(\mu(u_i)-1,\mu(v_i)-1),\qquad
 \sigma\colon (X_i,Y_i)\longmapsto(\bar u_i,\bar v_i),
\]
where $\bar u\df(\mu(u)-1)_1\in V\df F/F_2$.
Modulo series of weight $\ge n$, we have $\varphi(W)\equiv\mu(z^E)$ and
$\sigma(W)\equiv1$. Indeed, the linear extensions of
$u\mapsto\log\mu(u)$ and $u\mapsto\log(1+\bar u)$ map $\Lambda_n(F)$
into the space of series of weight $\ge n$. By inclusion--exclusion, the only terms
that remain in the image of $\prod_i(u_i-1)$ are those that depend on every factor.

We show that the coefficients of $W$ in degrees $<c$ are integral.
For a prime $p$, put $q\df p^{v_p(E)}$. Then $c-1<pq$, so
$Z_j$ has coefficients in $\Zloc$ for $j<c$ and in $p\Zloc$ for $j<q$.
In a product $Z_{j_1}\cdots Z_{j_t}$ with $\sum j_i<c$, at most $p-1$
of the indices are greater than or equal to $q$. For $t\ge p$ it suffices to use the bound
$v_p(t!)\le(t-1)/(p-1)\le t-p+1$.

Choose a word $P$ such that $\mu(P)_j=W_j$ for $j<c$.
Let $d$ denote both the homomorphism identifying $Y_i$ with $X_i$
and the corresponding homomorphism of free groups. Since $dW=1$,
replacing $P$ by $P(dP)^{-1}$ preserves these equalities and gives $dP=1$.
Then $P_F\df P(u_i,v_i)\in R\df\ker\pi$.
The weight-$c$ component of $\varphi(W-\mu(P))$ depends only on the linear
parts of the substitution. Modulo series of weight $\ge n$, we have
\[
 \mu(z^E P_F^{-1})\equiv1+\sigma\bigl(W_c-\mu(P)_c\bigr)=1-\sigma\mu(P)_c.
\]
Let $K$ be the image of $R$ in $V$. The last congruence gives $-\sigma\mu(P)_c\in\LL_c(V)$.
The equality $dP=1$ implies that $\mu(P)_c$ lies in the ideal generated by the differences $Y_i-X_i$.
Since $\bar v_i-\bar u_i\in K$, it follows from~\eqref{lieideal} that
$-\sigma\mu(P)_c\in(K)_{\rm Lie}$. In each bracket of length $c$, we lift one
argument from $K$ to $R$ and the others to $F$, obtaining $r\in R\cap F_c$
with $(\mu(r)-1)_c=-\sigma\mu(P)_c$. Thus $z^E P_F^{-1}r^{-1}\in F_n$,
whence $x^E\in\pi(F_n)\le H_n$.
\end{proof}

Taking $H_i=\gamma_i(G)$ gives $s(n)\mid\ell(n-2)$, proving
the implication \textup{(i)}$\Rightarrow$\textup{(iii)} of Theorem~\ref{classification}.

\section{Realization of dimension quotients}\label{realization}

By Pr\"ufer's theorem, the condition $\ell(n-2)A=0$ is equivalent to the existence of a decomposition of the form~\eqref{primary}.
The dimension and lower central series preserve restricted direct products of
groups and direct sums of Lie rings by functoriality with respect to the inclusions and projections.
Thus it suffices to realize $A=\Z/d\Z$, where $d=p^a\le n-2$, $p$ is prime and $a\ge1$.

\subsection*{Tensor relations}
Given pairs $(u_i,v_i)$ in a free abelian group $V$, let
$\mathcal P\le V^{\otimes d}$ be the subgroup generated by tensors in which two
distinct positions are occupied by $u_i,v_i$ for some $i$. The remaining factors
are arbitrary. We omit the tensor product sign. In an associative ring
we write $[x,y]=xy-yx$.

\begin{lemma}\label{pairs}
One can choose a free abelian group $V$ of finite rank, distinct elements $X_1,\ldots,X_d$ of a basis of this group,
a finite family of pairs $(u_i,v_i)$ and a homomorphism $\lambda\colon V^{\otimes d}\to\Z$
such that $w=[X_1,\ldots,X_d]\in\mathcal P$, $\lambda(w)=1$, and for every
bracket of $d$ arguments containing one of the pairs $(u_i,v_i)$,
the value of $\lambda$ on that bracket is divisible by $d$.
\end{lemma}

\begin{proof}
Put $U\df\Z[\mathfrak S_d]$, $X_1\df1\in U$,
$V\df U\oplus\bigoplus_{k=2}^d\Z X_k$, $P(C)\df CX_2\cdots X_d$ for $C\in U$.
For the right action $(a_1\cdots a_d)\pi\df a_{\pi(1)}\cdots a_{\pi(d)}$,
let $\Omega\in U$ be the Dynkin--Specht--Wever element, so that
$(a_1\cdots a_d)\Omega=[a_1,\ldots,a_d]$. Then $\Omega^2=d\Omega$.

For $C\in\mathfrak S_d$, $2\le k\le d$ and $s_k=(1\,k)$, take the pairs
\[
 (C,Cs_k),\qquad(C-X_k,X_k+Cs_k),\qquad(X_k,X_k)
\]
and add the pair $(\Omega,X_2)$. Bilinearity gives
$CX_k\equiv X_k(Cs_k)\pmod{\mathcal P}$ in any two positions,
that is, $P(Cs_k)\equiv P(C)s_k$ for all $C\in U$.
Since the $s_k$ generate $\mathfrak S_d$ and $\mathcal P$ is invariant,
$w=P(X_1)\Omega\equiv P(\Omega)\equiv0\pmod{\mathcal P}$.

Define an equivariant map $\varphi\colon V^{\otimes d}\to U$
by setting $\varphi(P(C)\pi)\df C\pi$ and sending all other basis words to zero.
Then $\varphi(\mathcal P)\subseteq\Omega U$. Indeed, words containing two
factors from $U$ or a repeated $X_k$ with $k\ge2$
map to zero, and the two remaining terms in the expansion of the middle pair
cancel. Since the coefficient of the identity in the group ring satisfies $[1](AB)=[1](BA)$, the functional $\lambda\df[1]\varphi$ satisfies
\[
 \lambda(w)=[1]\Omega=1,\qquad
 \lambda(\mathcal P\Omega)\subseteq[1](\Omega^2U)\subseteq d\Z.
\]
The assertion now follows from the Jacobi identity.
\end{proof}

\subsection*{Weights and coefficients}
Let $N$ be the number of pairs in Lemma~\ref{pairs}, and let $\mathcal X$ be the union
of the basis of $V$ and a set of new generators $Y_i,Z_i$, $1\le i\le N$. Choose
an integer $L>(4T+1)d$, where $T\df N+1$, and put
\[
 \kappa\df n-d,\quad m\df L\kappa,\quad h\df m-4T,\quad b\df p^n.
\]
For all admissible $i$ and $X\in\mathcal X$, consider the triples $\alpha=(v,c,e)$
in the following table. Assign to the vector $b^ev$ the weight $c$.
\begin{equation}\label{assign}
\begin{array}{c|cccccc}
 v& X & Y_i & Z_i & Y_i-b^Tu_i & Z_i-b^iv_i & X\\ \hline
 c& 1 & 2 & \kappa & \kappa+1 & \kappa+1 & \kappa\\
 e& 0 & L+i-T & (\kappa-1)L-2i & m-T-i & m-i & h
\end{array}
\end{equation}
Let $P(u,v)$ be a tensor of degree $d$ with $u,v$ in two prescribed
positions and fixed basis elements of $V$ in the remaining positions. Then
\begin{equation}\label{decomp}
 b^m P(u_i,v_i)=b^{m-T-i}P(Y_i,Z_i)-b^{m-T-i}P(Y_i-b^Tu_i,Z_i)
                    -b^{m-i}P(u_i,Z_i-b^iv_i).
\end{equation}
In the first term we use columns 2 and 3 of~\eqref{assign},
and for the differences in the other two terms we use columns 4 and 5, respectively.
By Lemma~\ref{pairs}, $b^mw$ is an integral linear combination of
products of weight $n$ in each of which the exponents $e$ sum to at least $m-T-N$.

Put $R\df\Z/b^{m+1}\Z$, $\mathcal T_0\df R\langle\mathcal X\rangle/
(\mathcal X)^{d+1}$, where $(\mathcal X)$ is the ideal generated by $\mathcal X$.
On the homogeneous component of degree $d$ define an $R$-linear form $\Lambda$.
On words containing at most one new letter or exactly two new letters
$Y_i,Z_j$ with $i\ge j$ in either order, apply $\lambda$ after substituting
$Y_i\mapsto b^Tu_i$, $Z_j\mapsto b^jv_j$ and reducing coefficients to $R$.
On all other words $\Lambda$ vanishes.
Since $d\mid b$, we have a well-defined homomorphism
$\nu\colon b^mR\to\Z/d\Z$, $\nu(b^ma)\df a\bmod d$.

\begin{lemma}\label{weighttest}
For each triple $\alpha=(v,c,e)$, let $A_\alpha\in\mathcal T_0$ have
zero constant term, linear part $b^ev$ and all coefficients divisible by
$b^{\max(0,e-1)}$. Every product of such elements of total weight
at least $n$ is homogeneous of degree $d$ and is mapped by $\Lambda$ into $b^mR$.
If its weight exceeds $n$, the product vanishes. On Lie brackets of weight at least $n$,
the map $\nu\Lambda$ vanishes.
\end{lemma}

\begin{proof}
For $l\le d$ factors of total weight $s\ge n$, of which $t$ correspond to the last
column of~\eqref{assign}, we have $\sum_{j=1}^l e_j-l\ge L(s-l+t)-(4T+1)d>m$
if $s>n$, $l<d$ or $t>0$. This leaves products of $d$ linear parts from the first
five columns with $\sum_j(c_j-1)=\kappa$.

If one of the factors corresponds to the fourth or fifth column,
all the others have weight $1$. In each position we have
\[
 \begin{aligned}
 \Lambda(\ldots,Y_i,\ldots)&\equiv b^T\Lambda(\ldots,u_i,\ldots)\pmod{b^{T+i+1}},\\
 \Lambda(\ldots,Z_i,\ldots)&\equiv b^i\Lambda(\ldots,v_i,\ldots)\pmod{b^{i+1}}.
 \end{aligned}
\]
In the first congruence, the only words that can contribute modulo $b^{T+i+1}$
are those with no other new letters or with just one other new letter $Z_j$, $j\le i$.
In the second, only words with no other new letters can contribute.
For these words the corresponding congruence holds as an equality.
By~\eqref{assign}, both differences, multiplied by the respective factors $b^e$,
lie in the kernel of $\Lambda$.

In the remaining cases, at least two factors must come from the second
and third columns. A nonzero value of $\Lambda$ is possible only for
$Y_i,Z_j$ with $i\ge j$ and all other arguments in $V$.
After substitution, the total exponent of $b$ is $m+i-j$.
For $i=j$ we obtain $b^m\lambda(P(u_i,v_i))$, and for $i>j$ we obtain zero.
For Lie brackets we apply Lemma~\ref{pairs}.
\end{proof}

\subsection*{The common construction}
Let $\mathcal T_0^+$ be the ideal of elements with zero constant term.
In both cases we define generators $a_\alpha$ of weights $c_\alpha$ as in~\eqref{assign}.

\smallskip\noindent
\emph{Lie rings.} Let $H$ be the Lie subring of $\mathcal T_0^+$ generated by
$\mathcal X$, and put $a_\alpha\df b^{e_\alpha}v_\alpha$.

\smallskip\noindent
\emph{Groups.} Let $H\le1+\mathcal T_0^+$ be the subgroup generated by
$x_X\df1+X$, $X\in\mathcal X$. Choose a word $g_\alpha$ in these generators
with vector of exponent sums $v_\alpha$, taking $g_\alpha=x_X$ when $v_\alpha=X$.
Put $a_\alpha\df g_\alpha^{b^{e_\alpha}}$.

In both cases $|H|$ is a power of $p$. The images $A_\alpha$ of the elements
$\delta a_\alpha$ in $\mathcal T_0$ satisfy the hypotheses of Lemma~\ref{weighttest}
(in the group case, by the bound on the coefficients of $P_{ne_\alpha}$ in~\S\,\ref{element}).
Hence $D_{n+1}^H$ is trivial and
\[
 \chi_0\colon D_n^H\longrightarrow\Z/d\Z,\qquad
 x\longmapsto\nu\Lambda(\delta x)
\]
is a homomorphism with $H_n\subseteq\ker\chi_0$. Here $\delta x$ is evaluated
in $\mathcal T_0$. Indeed, products of weight $\ge n$ lie in the component of
degree $d$, which has square zero. For groups, $[x,y]-1=x^{-1}y^{-1}(xy-yx)$,
so a commutator of weight $n$ corresponds, up to sign, to a Lie bracket
in the $A_\alpha$, since all terms of higher weight vanish.

\smallskip\noindent\emph{A preimage of $1$ under $\chi_0$.}
For Lie rings, Lemma~\ref{pairs} and identity~\eqref{decomp} in $U_{\Z}(H)$
give $z\df b^mw\in D_n^H$. For groups, put
$w_0\df[x_{X_1},\ldots,x_{X_d}]$, $z\df w_0^{b^m}$.
Then in $\mathcal T_0$ we have $z-1=b^mw$, since a commutator of length $d$
is determined by the linear parts of its arguments. In both cases $z\in H_{n-1}$
by the last column of~\eqref{assign}, since in the group case
$z=[x_{X_1}^{b^m},x_{X_2},\ldots,x_{X_d}]$.

We show that $z\in D_n^H$ also in the group case. Put
$I\df\Delta(H)$, $J\df\Lambda_n(H)$. Consider the homomorphism
\[
 \theta\colon\Z\langle\mathcal X\rangle\longrightarrow\Z[H],\qquad
 \theta(X)\df x_X-1\quad(X\in\mathcal X).
\]
Since $x_X^{b^h}-1\in\Lambda_\kappa(H)$, applying~\eqref{ann} in
$\Z[H]/\Lambda_\kappa(H)$ gives $b^{h+1}I\subseteq\Lambda_\kappa(H)$,
whence $b^{h+1}I^{d+1}\subseteq J$. For $g_j\in H$ with $g_j-1\equiv f_j\bmod I^{l_j+1}$,
$f_j\in I^{l_j}$, $l_j\ge1$, $\sum_j l_j=d$, we obtain
\[
 \prod_j(g_j^{b^{e_j}}-1)\equiv b^e\prod_j f_j\pmod J,\qquad
 e\df\sum_j e_j\ge h+2,\quad e_j\ge0.
\]
Indeed, by the bound in~\S\,\ref{element}, all terms of higher degree
belong to $b^{e-1}I^{d+1}+I^n\subseteq J$.

Apply this congruence to the products in~\eqref{decomp} with
$g_j=g_{\alpha_j}$, $f_j=\theta(v_{\alpha_j})$, $l_j=1$.
The left-hand sides lie in $J$ by the definition of weight, and $e\ge m-T-N\ge h+2$.
Lemma~\ref{pairs} gives $b^m\theta(w)\in J$.
Since $w_0-1\equiv\theta(w)\pmod{I^{d+1}}$, the same congruence for a single
factor gives $z-1\equiv b^m\theta(w)\equiv0\pmod J$.

\smallskip\noindent\emph{Passage to the quotient.}
Thus in both cases $\chi_0(z)=\nu(b^m\lambda(w))=1$.
By Lemma~\ref{shift} with $c=n$, the homomorphism
$\chi\df\chi_0\rho\colon D_n(K)\to\Z/d\Z$ is surjective, and $C\df\ker\chi$
contains $\gamma_n(K)$ and $D_{n+1}(K)$. It follows from $[C,K]\subseteq D_{n+1}(K)\subseteq C$
that $C$ is a normal subgroup of $K$ in the group case and an ideal in the Lie ring case.
In the group ring or enveloping algebra with augmentation ideal $I$,
the kernel of the map induced by the projection $K\to K/C$ is generated as an ideal
by the elements $\delta x$, $x\in C$. Modulo $I^{n+1}$ these elements form
an additive subgroup annihilated by $I$, since $\delta x\in I^n$.
Consequently,
\[
 D_n(K/C)=D_n(K)/C\cong\Z/d\Z,\qquad
 D_{n+1}(K/C)=\gamma_n(K/C)=
 \begin{cases}1&\text{for groups},\\0&\text{for Lie rings}.\end{cases}
\]
Since $z\in H_{n-1}$ and $\chi(z)=1$, the nilpotency class of $K/C$ is $n-1$.
This proves the implications \textup{(iii)}$\Rightarrow$\textup{(i), (ii)}
of Theorem~\ref{classification}. Taking $A=\Z/\ell(n-2)\Z$ shows that
the bound in Proposition~\ref{weightedexponent} is sharp even for finite groups.\qed

\section{Lie rings}\label{lierings}

\subsection*{The upper bound}
We prove the first assertion of Lemma~\ref{key}\,{\rm(iii)}.
Let $c<n$ and $x\in D_n(L)\setminus\gamma_{c+1}(L)$.
Localize at a prime $p$ for which the image of $x$ in
$(L/\gamma_{c+1}(L))\otimes\Zloc$ is nonzero.
We retain the notation $L$ after localization, which commutes with the formation of
the universal enveloping algebra, powers of its augmentation ideal and lower central terms.
Suppose that no pair $q,h$ satisfies the required conditions. As in~\S\,\ref{magnus}, taking $r=0$
in the definition~\eqref{cutoffs} gives integers satisfying the hypotheses of Lemma~\ref{coefs}.

Write $L=F/R$, where $F\df\LL(V)$ is a free Lie algebra over $S\df\Zloc$.
Apply Lemma~\ref{coefs} to $A\df U(F)=T(V)$ with coproduct $\Delta_0$
and filtration $I[d]\df I^d$. For $B_d\df\omega(L)/\omega(L)^{d+1}$,
the kernel of $V_d\to B_d$ is generated by the images of $ur$, $u\in A$, $r\in R$,
since $\ker(A\to U(L))=ARA=AR$ by $[R,F]\subseteq R$.

Let $\mathcal S$ be the antipode of the Hopf algebra $T(I)\subseteq\HH$,
graded by total degree in $T(V)$. For $u\in A$, $r\in F$, set
\begin{equation}\label{lift}
 P_r(u)\df\sum\letterof{u_{(1)}r}\,\mathcal S(\letterof{u_{(2)}}).
\end{equation}
Cocommutativity, the fact that $r$ is primitive, and the antipode identity give
\[
 \Delta_{\HH}P_r(u)=
 \sum\bigl(P_r(u_{(1)})\otimes\varepsilon(u_{(2)})1+
 \varepsilon(u_{(1)})1\otimes P_r(u_{(2)})\bigr)
 =P_r(u)\otimes1+1\otimes P_r(u).
\]
The component of length one is $\letterof{ur}$, and for $r\in R$ the image of
$P_r(u)$ in $T(\omega(L))$ is zero.

Choose a lift $f\in F$ of $x$ and set $\Omega\df\letterof f$.
As in~\S\,\ref{magnus}, we successively eliminate the coefficients $\lambda_j(\Omega)$,
keeping $\Omega$ primitive and its image $\letterof x$ in $T(\omega(L))$ unchanged.
Suppose that $\lambda_l(\Omega)=0$ for $l<j$. Then for $d=d_j$
the element $\lambda_j(\Omega)\in\LL_j(V_d)$ maps to zero in $B_d^{\otimes j}$,
since $x\in\omega(L)^n$, $d<n$, and $x$ is primitive.
By~\eqref{lieideal} it is a sum of brackets, each with one argument
of the form $ur$, $r\in R$. Replace this argument by $P_r(u)$ and
write each remaining argument as a linear combination of words $uv$ with $v\in V$,
lifting it by~\eqref{lift} with $r=v$.
The resulting sum of brackets $Z$ is primitive and maps to zero in $T(\omega(L))$.
Its components of length $<j$ vanish, and $\lambda_j(Z)=\lambda_j(\Omega)$
since $\Phi|_T=\id$. It remains to replace $\Omega$ by $\Omega-Z$.

By Lemma~\ref{coefs}, every component of the resulting $\Omega$ has internal
degree $\ge c+1$. The natural Hopf algebra homomorphism $T(I)\to A$,
$\letterof u\mapsto u$, sends $\Omega$ to a lift of $x$ in
$\Prim(A)\cap I^{c+1}=F\cap I^{c+1}=\gamma_{c+1}(F)$, contrary to the choice of $x$.

\subsection*{The exponent}
Let $L=L_1\supseteq L_2\supseteq\cdots$ be an $N$-series of a Lie ring.
In the notation of \S\,\ref{construction},
$D_n^L=L\cap\Lambda_n$, where $\Lambda_n\df\Lambda_n(L)$.

\begin{proposition}\label{lieexp}
For every such series and every $n\ge3$, we have $\ell(n-2)D_n^L\subseteq L_n$.
\end{proposition}
\begin{proof}
As in~\S\,\ref{upper}, let $c\df n-1$, $E\df\ell(c-1)$.
Write $L$ as $F/R$, where $F$ is the free Lie ring on generators
$y_{i,x}$ of weight $i$, $x\in L_i$, $i\ge1$, and $R$ is the kernel of the map $y_{i,x}\mapsto x$.
In $A\df U(F)$ let $I[n]$ be the additive subgroup generated by words of weight $\ge n$.
Since the image of $I[n]$ in $U(L)$ is $\Lambda_n$ and the kernel of $A\to U(L)$ is
$AR$, every lift $f\in F$ of $x\in D_n^L$ satisfies
\[
 f\equiv\sum_\alpha u_\alpha r_\alpha\pmod{I[n]},\qquad r_\alpha\in R,
\]
where the $u_\alpha$ are possibly empty words in the generators.

Let $P$ be the projection of $A$ onto $\ker\varepsilon$ with kernel $\Z1$ and let $*$ denote the convolution product on $\operatorname{End}_{\Z}(A)$. Put
\[
 Q\df E\sum_{j=1}^{c-1}\frac{(-1)^{j-1}}j P^{*j}.
\]
The operator $Q$ preserves weight and satisfies $Q(f)=Ef$. On a product of $l<c$ primitive
elements it agrees with $E\log^*(\id)$, since $P^{*j}$ vanishes on such a product
for $j>l$. Over $\Q$ the image of the first Eulerian idempotent $\log^*(\id)$
is contained in $\Prim(A\otimes\Q)$. Applied to a product of $l<c$ distinct formal
generators, $Q$ therefore gives an integral linear combination of multilinear Lie
brackets by~\S\,\ref{partitions}. Substitution of the letters of $u_\alpha$ and
$r_\alpha$ for these generators gives $Q(u_\alpha r_\alpha)\in R$ for $|u_\alpha|<c-1$.

Subtract the sum of these elements from $Ef$. Modulo $I[n]$ we are left with a linear combination of
products obtained by permuting $c$ factors of weight $1$, one of which lies in the image $K$
of the ideal $R$ under the projection onto the component of weight $1$.
Indeed, on a product of primitive elements, $P^{*j}$ acts as a sum of permutations of the factors.
As in the proof of Proposition~\ref{weightedexponent}, the component of weight $c$
lies in $(K)_{\rm Lie}$ by~\eqref{lieideal}. Lifting the distinguished argument
to $R$ gives $Ef\in R+(F\cap I[n])$, whence $Ex\in L_n$.
\end{proof}

Taking $L_i=\gamma_i(L)$ gives $\ell(n-2)D_n(L)\subseteq\gamma_n(L)$,
which is the implication \textup{(ii)}$\Rightarrow$\textup{(iii)}
in Theorem~\ref{classification}.

\subsection*{Finite Lie rings}
We prove the second assertion of Lemma~\ref{key}\,{\rm(iii)}.
Let $n\df ph$, $r=0$, $c\df h+p-1$. In the notation of \S\,\ref{form},
consider the Lie subring $H$ generated by $E$ in
$T_R(E)/\bigoplus_{j>p}E^{\otimes_R j}$. Give every element of $E$ weight $1$
and give each $c_w$ a second weight $h$. Let $\operatorname{pr}_p$ be the projection onto
the component of degree $p$ and set $\psi\df F\circ\operatorname{pr}_p$ on $H$.
Then $\psi(H_{c+1})=0$. Indeed, a bracket of length $p$ and weight $\ge h+p$
has at least two arguments of the form $c_w$. After reduction to left-normed
brackets, the assertion follows from~\eqref{evaluate} and the identity
$T(\ldots,C,\ldots,C,\ldots)=0$.

In $U_{\Z}(H)$, for $i\in V\cup\{*\}$, we have
\[
 (qh_i)^p=\prod_{a=1}^p c_{(i,a)}\in\Lambda_{ph}(H).
\]
Indeed, as in~\S\,\ref{element}, the indices $s$ in each mixed term
are distinct, and by~\eqref{mixed} its coefficient annihilates the factor $e_{w,s_0}$
with largest index $s_0$. For the same reason, in a bracket of length $p$ in the elements
$qh_i$ we may replace the first argument $qh_i$ by $c_{(i,1)}$.
Multiplying~\eqref{jacobson} with $Z_i=qh_i$ by $p^{2n}$ and using
$p^{2n+1}q^p\omega(H)=p^N\omega(H)=0$, we obtain
\[
 z\df p^{2n}J(qh_i)=p^{N-1}J(h_i)\in D_{ph}^H\cap H_c .
\]
Moreover, $pz=0$ and $\psi(z)=p^{N-1}F(J(h_i))\ne0$ by~\S\,\ref{element}.
Hence the image of $z$ in $\bar H\df H/H_{c+1}$ has order $p$.
Applying Lemma~\ref{shift} to $\bar H$ with the induced $N$-series, we obtain
a finite Lie ring $L$ in which this image belongs to
$D_{ph}(L)\cap\gamma_c(L)$ and $\gamma_{c+1}(L)=0$.
Thus $L$ has class $c$. This proves Lemma~\ref{key}.\qed

\section{Metabelian groups}\label{metabelian}

\begin{theorem}\label{metbound}
For every metabelian group $G$ and every $n\ge1$,
\[
                         D_n(G)^2\le\gamma_n(G).
\]
\end{theorem}
\begin{proof}
Let $n\ge2$ and $x\in D_n(G)$. Since $D_n$ commutes with directed unions,
we may assume that $G$ is finitely generated. Write $M=G'$ additively.
Let $\pi\colon F\twoheadrightarrow G$ be a free presentation of finite rank $m\ge1$
with kernel $R$. By Smith normal form and Nielsen transformations we may
choose a basis $y_1,\ldots,y_m$ of $F$ in which $RF'/F'$ is diagonal.

Put $\mathfrak f\df\Delta(F)$ and $\mathfrak r\df\ker(\Z[F]\to\Z[G])$.
Choose $u\in F$ with $\pi(u)=x$. Then $u-1\in\mathfrak f^n+\mathfrak r$.
Since $r\mapsto r-1$ induces an epimorphism $R\to\mathfrak r/\mathfrak f\mathfrak r$,
we can choose $r\in R$ with $u-r\in\mathfrak f^n+\mathfrak f\mathfrak r$.
Thus $w\df ur^{-1}$ lifts $x$ and lies in $F'$, since
$w-1\in\mathfrak f^n+\mathfrak f\mathfrak r\subseteq\mathfrak f^2$. Write
\[
 w-1\equiv\sum_\nu m_\nu(g_\nu-1)(r_\nu-1)\pmod{\mathfrak f^n},
 \qquad g_\nu\in F,\quad r_\nu\in R,\quad m_\nu\in\Z.
\]

For $\mathbf t\in\Z_{\ge0}^m$ define $A_{\mathbf t}\colon F\to G$ by
$A_{\mathbf t}(y_i)=\pi(y_i)^{t_i}$. Then $A_{\mathbf t}(R)\le M$ by diagonality.
Put $A=A_{\mathbf t}$, $B=A_{\mathbf s}$, $C=A_{\mathbf t+\mathbf s}$
and extend $Q(g)=A(g)^{-1}B(g)^{-1}C(g)\in M$ linearly to $\Z[F]$.
For $a\in G$ let $\partial_a\colon\Z[G]\to M$ be the linear extension of $g\mapsto[g,a]$.
Iterating $[uv,a]=[u,a]^v[v,a]$ gives
\[
 \partial_a((g_1-1)\cdots(g_j-1))=[g_1,a,g_2,\ldots,g_j]\in\gamma_{j+1}(G)
 \qquad(j\ge1).
\]
Since $C(g)=B(g)A(g)Q(g)$, expanding $C(gh)$ and extending $A$ linearly gives
\[
 Q(v(h-1))=Q(v)^{C(h)}-Q(v)+\partial_{B(h)}(A(v))^{A(h)}
 \qquad(v\in\mathfrak f,\ h\in F).
\]
For $j\ge2$ and $v\in\mathfrak f^{j-1}$ the last term lies in $\gamma_j(G)$.
Since $Q(\mathfrak f)\subseteq M$, induction gives
$Q(\mathfrak f^j)\subseteq\gamma_j(G)$ for $j\ge2$.

Put $f(\mathbf t)\df A_{\mathbf t}(w)\bmod\gamma_n(G)$. As $A(r_\nu)$ and
$C(r_\nu)$ lie in $M$, they act trivially on $M$. Applying $Q$ to the congruence
for $w-1$ therefore gives, modulo $\gamma_n(G)$,
\[
 f(\mathbf t+\mathbf s)-f(\mathbf t)-f(\mathbf s)
 =\sum_\nu m_\nu[A(g_\nu),B(r_\nu)].
\]
For $\mathbf s=\mathbf1=(1,\ldots,1)$ the sum vanishes. For $\mathbf s=e_i$,
each $b=B(r_\nu)$ is a power of $\pi(y_i)$ lying in $M$.
Thus $[A(g_\nu),b]=b-b^{A(g_\nu)}$ is independent of $t_i$, since
$\pi(y_i)$ fixes $b$ and the action on $M$ factors through $G/M$.
The first difference of $f$ in each variable is therefore independent of that variable.
Hence $f$ is multiaffine and
$f(\mathbf t+\mathbf1)-f(\mathbf t)=\bar x$, where $\bar x=x\bmod\gamma_n(G)$.

This is a formal polynomial identity, since inclusion--exclusion on $\{0,1\}^m$
recovers the coefficients of a multiaffine polynomial with coefficients in any abelian group.
As $w\in F'$, we have $f(0)=f(e_i)=0$. Thus the polynomial
\[
 P(z)\df f(z\mathbf1)=\sum_{j=1}^m b_j(z)_j,\qquad
 (z)_j\df z(z-1)\cdots(z-j+1),
\]
has zero linear coefficient. The change of basis from monomials to falling
factorials is unitriangular over $\Z$. With $(z)_0\df1$ we have $(z+1)_j-(z)_j=j(z)_{j-1}$. Thus
the identity $P(z+1)-P(z)=\bar x$ gives $b_1=\bar x$ and $jb_j=0$ for $j\ge2$.
Taking the coefficient of $z$ in the expansion of $P$ yields $\bar x=\sum_{j\ge2}(-1)^j(j-1)!\,b_j$.
For even $j$ we have $j\mid 2(j-1)!$. Thus $2\bar x$ has odd order,
whereas $\bar x$ has $2$-power order by Gupta's theorem~\cite{G91}.
Hence $2\bar x=0$.
\end{proof}

\begin{corollary}\label{metclass}
For each $n\ge4$ the dimension quotients of metabelian groups and of
metabelian Lie rings are precisely the elementary abelian $2$-groups.
One can require $\gamma_n(G)=D_{n+1}(G)=1$ and
$\gamma_n(L)=D_{n+1}(L)=0$. For a finite quotient one can take a
finite $2$-group and a finite Lie ring with additive group a $2$-group.
\end{corollary}
\begin{proof}
Necessity follows from Theorem~\ref{metbound} and the theorem of Passi and Sicking~\cite{PS}. For sufficiency take $d=2$ in
\S\,\ref{realization} and replace $\mathcal T_0$ by $\mathcal T_0/U$, where
\[
 U\df\{v\in(\mathcal T_0)_2\mid \Lambda(v)\in 2b^mR\}.
\]
This is an ideal concentrated in top degree. Lemma~\ref{weighttest}
remains valid with $\Lambda$ reduced modulo $2b^mR$. Writing $\nu$ also for
the induced map $b^mR/(2b^mR)\to\Z/2\Z$, we still have $\nu\Lambda(\delta z)=1$.

Now $H_2$ is abelian. Indeed, commutators depend only on the linear
parts, which are spanned by the columns of~\eqref{assign} of weight at least
two. Their pairwise brackets lie in $U$ by Lemma~\ref{weighttest} if
the total weight is at least $n$. Otherwise, since $\kappa=n-2$, both entries come from the
second column and $\Lambda([Y_i,Y_j])=0$.
In Lemma~\ref{shift} the elements of $B_2$ take values in $H_2$ in the group case
and have coefficients in $H_2$ in the Lie ring case. Hence $K$ is metabelian
since $\gamma_2(K)=B_2$. The conclusion follows as in \S\,\ref{realization}.
\end{proof}

\medskip
{\footnotesize\noindent\textbf{AI Declaration.}
ChatGPT (OpenAI, model~GPT-6.0) was used for language editing,
proofreading, grammatical correction and \LaTeX{} manuscript preparation.
It was also used to discuss possible approaches to the construction and to assist
with checking and refining intermediate estimates and proofs, under the author's
mathematical supervision and guidance. The author takes full responsibility for
all mathematical arguments and for the accuracy and correctness of the final manuscript.\par}

\end{document}